\documentclass[11pt, reqno]{amsart}
\usepackage[dvipsnames]{xcolor}
\usepackage{subfiles}
\usepackage{subcaption}
\usepackage[utf8]{inputenc}
\usepackage{amscd,amsmath,amssymb,amsthm,yfonts,mathrsfs,hhline,tikz,dsfont,tikz-cd,mathabx,esvect,accents,dsfont}
\usepackage{wasysym}
\usepackage{enumitem}
\usetikzlibrary{arrows, decorations.markings, decorations.pathreplacing, patterns, calc, intersections, through}
\tikzset{>=latex}
\tikzcdset{arrow style=math font}
\usetikzlibrary{decorations.pathmorphing, intersections, shapes}

\usepackage[bookmarks=true, bookmarksopen=true,%
bookmarksdepth=3,bookmarksopenlevel=2,%
colorlinks=true,%
linkcolor=blue,%
citecolor=blue,%
filecolor=blue,%
menucolor=blue,%
urlcolor=blue]{hyperref}

\usepackage[centering,margin=1.2in]{geometry}
\usepackage[matrix,arrow,curve]{xy}
\global\binoppenalty=10000
\usepackage{todonotes,setspace} 
\usepackage{verbatim}
\usepackage{graphicx}
\usepackage[capitalise]{cleveref}
\DeclareMathAlphabet{\mathpzc}{OT1}{pzc}{m}{it}

\newtheorem{theorem}{Theorem}[section]

\newtheorem{lemma}[theorem]{Lemma}

\newtheorem{prop}[theorem]{Proposition}
\newtheorem{cor}[theorem]{Corollary}

\theoremstyle{definition}
\newtheorem{defn}[theorem]{Definition}
\newtheorem{remark}[theorem]{Remark}
\newtheorem{example}[theorem]{Example}

\numberwithin{equation}{section}

\def\beq{\begin{equation}}
\def\eeq{\end{equation}}

\newcommand{\longra}{\longrightarrow}

\newcommand{\hr}[1]{\left(#1\right)} 
\newcommand{\ha}[1]{\left\langle#1\right\rangle} 
\newcommand{\hc}[1]{\left\{#1\right\}} 

\def\le{\leqslant}
\def\ge{\geqslant}

\def\Ad{\operatorname{Ad}}
\def\Aut{\operatorname{Aut}}

\def\b{\mathfrak b}
\def\bs{\boldsymbol}

\def\Cc{\mathcal C}
\def\Cl{\operatorname{Cl}}

\def\Diffeo{\operatorname{Diffeo}}

\def\eps{\varepsilon}

\def\fl{\mathrm{fl}}
\def\Frac{\operatorname{Frac}}

\def\Gc{\mathcal G}
\newcommand\Grm{\mathrm G}

\def\Id{\operatorname{Id}}

\def\la{\lambda}
\def\longra{\longrightarrow}
\def\La{\Lambda}
\def\Lbb{\mathbb L}

\newcommand\Mor{\operatorname{Mor}}

\newcommand\Pt{\operatorname{Pt}}

\def\Sm{\mathcal B_{\mathrm{mut}}}
\def\Sf{\mathcal B_{\mathrm{fr}}}

\def\tri{\underline\Delta}
\def\Tbb{\mathbb T}

\def\Xc{\mathcal X}
\def\Pbb{\mathbb P}
\def\Fc{\mathcal F}

\def\Z{\mathbb Z}

\title[Filling punctures in quantum Teichm\"uller theory]{Filling punctures in quantum Teichm\"uller theory}

\author[Corey Lunsford]{Corey Lunsford}
\author[Gus Schrader]{Gus Schrader}
\author[Alexander Shapiro]{Alexander Shapiro}

\begin{document}

\maketitle

\begin{abstract}
We quantize the operation of filling a puncture on a marked surface with non-empty boundary, in the setting of Fock and Goncharov's framed $\mathrm{PGL}_2$-local systems. Classically, this is a coisotropic reduction: one imposes trivial monodromy around the puncture and forgets the framing there. We construct its quantum counterpart in cluster charts and show that it is compatible with flips of ideal triangulations, which yields a reduction of the universally Laurent algebra of the punctured surface. We then prove that the reduced algebra is isomorphic to the universally Laurent algebra of the filled surface, equivariantly with respect to the mapping class group. As an application, we obtain, under mild assumptions, a similar description of the universally Laurent algebra of a surface glued along two boundary circles with a single marked point each. These results can be viewed as algebraic versions of the propagation of vacua and of the gluing axiom of a modular functor in quantum Teichm\"uller theory.
\end{abstract}

\setcounter{tocdepth}{1}
\tableofcontents

\section{Introduction}
\label{sec:intro}

Marked surfaces and their ideal triangulations are a source of prototypical examples in cluster theory~\cite{FG06b,FST08}. In this setting, cluster mutation has a simple combinatorial meaning as a diagonal flip inside of a quadrilateral shared by a pair of such triangulations. The associated totally positive spaces recover versions of the Teichm\"uller space of the surface. This class of examples also served as a major impetus for the quantization of cluster varieties, beginning with the quantum Teichm\"uller spaces of Chekhov--Fock and Kashaev~\cite{CF99,Kas98} and culminating with the general quantization of cluster $\Xc$-varieties by Fock and Goncharov~\cite{FG09a,FG09b}. Their construction associates to any quiver $Q$ its \emph{universally Laurent algebra} $\Lbb_Q$ over $\mathbb{Z}[q^{\pm1}]$, which carries a canonical action of the cluster modular group by quantum cluster transformations. In particular, the universally Laurent algebra associated to a marked surface becomes a representation of the surface mapping class group.

From the algebro-geometric point of view of~\cite{FG06b,GS19}, the cluster $\Xc$-varieties attached to marked surfaces are moduli spaces of \emph{framed} local systems. In the original Fock--Goncharov setup, marked surfaces may have boundary conditions of two kinds, called \emph{punctures} and \emph{boundary marked points}. For a split reductive group $G$, the space $\Xc_{G,S}$ parametrizes isomorphism classes of pairs consisting of a $G$-local system on $S$ and a reduction of its structure group to a Borel subgroup $B$ (equivalently, an invariant flag in the fiber) in the neighborhood of each special point of~$S$. When $G$ is semisimple of adjoint type, $\Xc_{G,S}$, with pinnings added on boundary intervals, carries a cluster Poisson structure~\cite{GS19}. In this paper we focus on the case $G=\mathrm{PGL}_2$, where such flags simply amount to a point in the fiber of the associated $\Pbb^1$-bundle, and $\Xc_{\mathrm{PGL}_2,S}$ is the cluster $\Xc$-variety defined by the ideal triangulations of~$S$.

A puncture $p$ is a boundary circle with a flag invariant under the monodromy around $p$, so that this monodromy acquires a well-defined image in the torus $B/U$, where $U$ is the unipotent radical of~$B$. From the point of view of the combinatorics of ideal triangulations, punctures correspond to shrinking the circle down to a single special point, so that the boundary circle is not among the set of arcs in an ideal triangulation. For $G=\mathrm{PGL}_2$ the image of the monodromy in $B/U$ is the ratio of its two eigenvalues. In the cluster coordinates of a triangulation without self-folded triangles at $p$, it is the product of the $\Xc$-variables over the half-arcs incident to $p$, and is a Casimir of the cluster Poisson structure. In~\cite{SS25}, the notion of a Fock--Goncharov puncture was enhanced to that of a \emph{tacked circle} boundary condition. It involves the additional geometric data of a chosen point (the ``tack'') on the boundary circle $p$, at which the framing data now consists of a decorated flag $\Fc\in G/U$ whose projection to $G/B$ is invariant under the monodromy around~$p$.

A boundary circle with $k$ boundary marked points carries the framing data of $k$ flags subject only to the condition that each consecutive pair (relative to the cyclic order) is in generic position. So for a general $G$, the boundary condition corresponding to a circle with a single marked point is at the opposite end of the spectrum from one containing a single tack. In the former case, the underlying flag and its image under the monodromy are in generic relative position $w_0\in B\backslash G/B$, where $w_0$ is the longest element of the Weyl group, while in the latter they are identical, i.e.\ in relative position $1\in B\backslash G/B$.

\subsection{Gluing and filling}

An important problem in the theory is to understand how the quantized algebras, and the corresponding mapping class group representations, behave under certain natural geometric operations on surfaces. The first such operation consists of gluing together a pair of tacked circles $c_\pm$ on a surface $S^c$ (and then forgetting the data of the tack) to produce a new surface~$S$. Fock and Goncharov conjectured\footnote{Strictly speaking, the conjecture there concerned puncture boundary conditions, i.e.\ did not include data of tacks.}~\cite[Section~6.2]{FG09a} that the quantized algebra of $S$ is recovered from that of $S^c$ by a procedure modeled on the gluing axiom of a modular functor, see also~\cite[Conjectures~2.27 and~2.29]{GS19}. In~\cite{SS25} a precise algebraic form of this \emph{algebraic modular functor conjecture} was proved for the groups $\mathrm{PGL}_n$.

The second operation is \emph{filling} a puncture. In the language of conformal field theory this corresponds to the ``propagation of vacua''~\cite{TUY89}, whereby the space of conformal blocks on $S$ is recovered from that on $S^p = S \setminus \{p\}$ by inserting the vacuum at the extra point. On the classical level, the moduli space $\Xc_{\mathrm{PGL}_2,S}$ is obtained from $\Xc_{\mathrm{PGL}_2,S^p}$ by a \emph{coisotropic reduction}: restricting to the locus where the monodromy around $p$ is trivial and then forgetting the framing there. The quantization of this operation was not addressed in~\cite{SS25}.

The first goal of this paper is to work out the details of the quantum filling operation in the fundamental case $G=\mathrm{PGL}_2$, and establish the main conceptual tools needed to handle the general case. The second goal of the paper is to use filling to give a reformulation of the modular functor property for another class of boundary conditions. Namely, instead of tacked circles, we glue a pair of $\mathrm{PGL}_2$ ``Coxeter boundaries'' $c_\pm$, that is, boundary circles each carrying a single marked point~$m_\pm$.\footnote{Note that for $G=\mathrm{PGL}_2$, the only Coxeter element is $w_0$ itself.} In forthcoming work of the first author~\cite{Lun}, it is shown for a split reductive group $G$ that there is a geometric gluing map from the moduli space of framed $G$-local systems on $S^c$ to that on~$S$. It is defined on the locus where the ``Steinberg slice coordinates'' of the monodromies around $c_+$ and $c_-$ agree, and its image has complement of codimension at least two. Here we quantize this construction for $\mathrm{PGL}_2$. The main geometric idea (see Section~\ref{rem:pgl2-sl2}) is that gluing the circles $c_+$ and $c_-$ to each other via amalgamation~\cite{FG06a} produces a surface $S^p$ in which the identified marked points $m_\pm$ become a puncture $p$, which we can then fill to obtain~$S$.

\subsection{Main results}

Let us now describe our main results in more detail. Let $S$ be a marked surface admitting a triangulation without self-folded triangles, and let $S^p$ be obtained from $S$ by adding an extra puncture $p$ in a connected component with non-empty boundary. For an ideal triangulation $\tri^p$ of $S^p$ we write $\Tbb_{\tri^p}$ for the corresponding quantum torus, and $\Lbb_{\tri^p}$ for its universally Laurent subalgebra. In each $p$-regular triangulation $\tri^p$ of $S^p$, that is, one without self-folded triangles at~$p$, we define a left ideal $I_{\tri^p} \subset \Tbb_{\tri^p}$, the \emph{puncture ideal} (Definition~\ref{defn:ideal}). It is generated by a central ``Casimir'' element $\Omega_{\tri^p}$ and a ``telescopic generator'', a $q$-deformed sum of partial products of the cluster variables around~$p$. At $q=1$, $\Omega_{\tri^p}$ and the telescopic generator are, up to units, the difference of the two diagonal entries and the off-diagonal entry of the monodromy around $p$ written in the basis adapted to the framing, so that $I_{\tri^p}$ cuts out precisely the locus of trivial monodromy around~$p$. Writing $N_{\tri^p}$ for the normalizer of $I_{\tri^p}$ in $\Tbb_{\tri^p}$, we define the \emph{$p$-reduced universally Laurent algebra}
$$
\overline\Lbb_{\tri^p} \;=\; \frac{N_{\tri^p}\cap \Lbb_{\tri^p}}{I_{\tri^p}\cap \Lbb_{\tri^p}}.
$$

\begin{theorem}[Theorems~\ref{thm:intertwine}, \ref{thm:equi}, and~\ref{thm:fill}]
\label{thm:A}
Quantum cluster mutations between $p$-regular triangulations of $S^p$ descend to isomorphisms of the reduced algebras $\overline\Lbb_{\tri^p}$, so that there is a well-defined reduced algebra $\overline\Lbb_{S^p}$ independent of the choice of~$\tri^p$. Furthermore, there is a $\Gamma_{S^p;p}$-equivariant isomorphism
$$
\psi_p \colon \Lbb_S \simeq \overline\Lbb_{S^p},
$$
where the stabilizer $\Gamma_{S^p;p}$ of $p$ in the mapping class group $\Gamma_{S^p}$ acts on $\Lbb_S$ via the forgetful homomorphism $\Gamma_{S^p;p}\to\Gamma_S$.
\end{theorem}

Now let $S^c$ be a possibly disconnected marked surface with two Coxeter boundaries $c_\pm$, let $S^p$ be obtained from $S^c$ by amalgamating $c_+$ with $c_-$, so that their marked points become a puncture $p$, and let $S$ be obtained from $S^p$ by forgetting $p$, with $c$ the image of~$c_\pm$. We call a triangulation $\tri^c$ of $S^c$ \emph{$c_\pm$-isolating} if each of $c_+$ and $c_-$ is cut off from the rest of $S^c$ by a single arc of $\tri^c$, with no special point in between. We then write $\tri$ for the triangulation of $S$ obtained from $\tri^c$ by gluing (see Proposition~\ref{prop:cut-glue}). The amalgamation of a $c_\pm$-isolating triangulation $\tri^c$ of $S^c$ along $c_\pm$ produces a triangulation $\tri^p_c$ of $S^p$ in which $p$ is incident to the amalgamated arc $c$ twice, see Figure~\ref{fig:cyl}. At $q=1$, the puncture ideal $I_{\tri^p_c}$ at $p$ cuts out the locus where the framed local system on $S^c$ descends to~$S$. Let $\Lbb^c_{\tri^p_c}$ be the universally Laurent algebra of $\tri^p_c$ with the arc $c$ frozen. We define
$$
\overline\Lbb_{\tri^c} \;=\; \frac{\Lbb^c_{\tri^p_c}\cap N_{\tri^p_c}}{\Lbb^c_{\tri^p_c}\cap I_{\tri^p_c}},
$$
and prove:

\begin{theorem}[Theorems~\ref{thm:thaw} and~\ref{thm:mcg}]
\label{thm:B}
Suppose that the connected component of $S$ containing $c$ has non-empty boundary. Let $\tri^c$ be a $c_\pm$-isolating triangulation of $S^c$ without self-folded triangles, and let $\tri$ be the triangulation of $S$ obtained from it by gluing. There is a canonical isomorphism
$$
\kappa_{\tri^c}\colon \Lbb_{\tri} \simeq \overline\Lbb_{\tri^c},
$$
compatible with the morphisms of the Ptolemy groupoids of $S$ and $S^p$, and intertwining the actions of the stabilizer $\Gamma_{S;c}$ of $c$ in~$\Gamma_S$.
\end{theorem}

\subsection{Cluster quantum coisotropic reduction}

The proofs of both theorems rely on a cluster-chartwise version of quantum coisotropic reduction, which we hope will prove useful beyond our immediate context here. The main ingredients of the procedure are as follows:

\begin{enumerate}
\item \emph{Flip equivariance.} We show that the puncture ideals are transported to each other by the quantum mutation flipping edge $e$ after localization at an Ore set of binomials in $Y_e$ (Lemma~\ref{lem:transport}), and that, for flips between $p$-regular triangulations, the localized ideal $I_{\tri^p,e}$ satisfies $I_{\tri^p,e}\cap\Tbb_{\tri^p}=I_{\tri^p}$ (Lemma~\ref{lem:saturation}). Hence mutation respects puncture ideals and their normalizers, and descends to the reductions (Theorem~\ref{thm:intertwine}).
\item \emph{Reduction of tori in special charts.} We identify certain cluster charts in which the $p$-reduced quantum torus $\overline\Tbb_{\tri^p}=N_{\tri^p}/I_{\tri^p}$ is itself a quantum torus. In our application, these charts correspond to $p$-isolating triangulations, in which exactly two arcs are incident to $p$, neither of which is a loop. The two triangles adjacent to these arcs form a punctured disk, called an ``eye'' (Definition~\ref{defn:eye}). Collapsing the eye to a single arc, we obtain a triangulation $\tri$ of $S$ together with a ``filling isomorphism'' $\Tbb_{\tri}\simeq\overline\Tbb_{\tri^p}$, provided that $\tri$ has no self-folded triangles (Lemma~\ref{lem:torus-iso}).
\item \emph{Groupoid compatibility.} The filling isomorphism a priori depends on the arc of $\tri$ on which the eye sits. Moving the eye to an adjacent arc is an ``eye-roll'' given by a pair of flips on $S^p$ (Definition~\ref{defn:eyeroll}), and we show that it respects the filling isomorphisms on the $p$-reduced universally Laurent algebras (Corollary~\ref{cor:torusroll}).
\item \emph{Universally Laurent elements.} We show that the filling isomorphism restricts to an isomorphism $\Lbb_{\tri}\simeq\overline\Lbb_{\tri^p}$, first for an eye on a boundary edge, where every flip of $S$ lifts to a flip of $S^p$ (Proposition~\ref{prop:boundary-eye}), and then, by (3), for any eye (Theorem~\ref{thm:equi}).
\end{enumerate}

Together, these four steps prove Theorem~\ref{thm:A}, and it remains to address gluing. In~\cite{SS25}, the gluing isomorphism is built from an explicit intertwiner. Here, we deduce Theorem~\ref{thm:B} from Theorem~\ref{thm:A} by passing from the amalgamated chart $\tri^p_c$ to a $p$-isolating one. This requires a flip at $c$, and it is not clear a priori that classes in $\overline\Lbb_{\tri^c}$ have representatives that remain Laurent under this flip. We circumvent this by means of a ``sweep'' (Definition~\ref{def:sweep}), a sequence of flips at the arcs incident to $p$ along which conjugation by every quantum dilogarithm is an automorphism of a suitable completion, so that the transport and saturation results of Section~\ref{sec:closing} can be applied along the whole sequence at once.

\subsection{Related work and outlook}

In this paper we restrict ourselves to the case $G = \mathrm{PGL}_2$ because it already contains many of the conceptual and technical ingredients needed in general. The extension to $\mathrm{PGL}_n$ will appear in the upcoming work~\cite{Lun}. More generally, a circle carrying a single flag admits a boundary condition for each $u\in W(G)$, requiring the flag and its image under the monodromy to be in relative position~$u$. A tack and a single marked point are the extreme cases $u=1$ and $u=w_0$ (which exhaust all cases for $G = \mathrm{PGL}_2$). In higher rank, the natural analogue of our Coxeter boundaries is the case of a Coxeter element $u$, which will also be studied in~\cite{Lun}. The reduction of Theorem~\ref{thm:B} is stated for $c_\pm$-isolating triangulations of~$S^c$. Removing this hypothesis would in particular cover the case in which a component of $S^c$ has $m_+$ or $m_-$ as its only special point, for instance a surface of positive genus with a single Coxeter boundary.

We refer to~\cite{CS23, BGMS24, BCD26} for earlier work on coisotropic reductions of cluster Poisson varieties. In~\cite{BGMS24}, moduli spaces of local systems with non-generic monodromy around a puncture are expected to be reductions of those from~\cite{FG06b}. In~\cite{BCD26}, the Teichm\"uller spaces of genus two surfaces with one and two holes are obtained by coisotropic reduction from spaces of unipotent upper-triangular matrices. The upcoming work~\cite{BP} treats the dual Poisson--Lie group, the classical limit of $U_q(\mathfrak{sl}_n)$, in its cluster realization~\cite{SS19} on a punctured disk with two marked points. There, the monodromy around the puncture is restricted to special conjugacy classes, and the full flag preserved by it is reduced to a point of a partial flag variety~$G/P$. Filling a puncture is the extreme case $P=G$, in which the monodromy is trivial and the flag is forgotten altogether. Finally, ideals of a similar nature, generated by Casimirs and telescopic generators, appear in~\cite{BGMS24, BCD26} and in the definition of the chromatic Lagrangian in~\cite{SSZ25}, where their quantum versions are shown to be compatible with mutations.

\subsection{Organization of the paper}

In Section~\ref{sec:ptolemy} we recall marked surfaces, ideal triangulations, Ptolemy groupoids, and the cutting and gluing functors of~\cite{SS25}. Section~\ref{sec:qcv} reviews quantum cluster $\Xc$-varieties, and Section~\ref{sec:seed-surface} the cluster seeds attached to triangulations. Section~\ref{sec:closing} contains the construction of the puncture ideals and the proof of Theorem~\ref{thm:A}. Section~\ref{sec:gluing} contains the proof of Theorem~\ref{thm:B}.

\subsection*{Acknowledgments}
The authors thank M.\,Bershtein, L.\,Chekhov, S.\,Choy, D.\,Cueto Noval, P.\,Di Francesco, M.\,Gekhtman, I.\,Ip, R.\,Kedem, M.\,Prokushkin, M.\,Semenyakin, M.\,Shapiro, and all participants of the seminar on cluster algebras and coisotropic reduction in the Spring of 2023 for many helpful discussions. A.S.\ was supported by the European Research Council under the European Union's Horizon 2020 research and innovation programme under grant agreement No 948885 and by the Royal Society University Research Fellowship. G.S.\ and C.L.\ were supported by the NSF under grant DMS 2302624.

\subsection*{AI statement}
The authors made use of AI tools in improving the exposition, streamlining several proofs, and proofreading the manuscript. These tools also helped the authors identify errors and suggest fixes to their original proof of the main result of Section~\ref{sec:gluing}. The authors take full responsibility for the contents of this manuscript.

\section{Enhanced Ptolemy groupoids}
\label{sec:ptolemy}

We start this section by recalling the notions of marked surfaces and ideal triangulations following~\cite{FG06b}, and proceed by discussing their enhanced Ptolemy groupoids and cutting and gluing functors following~\cite{SS25}.

\subsection{Marked surfaces}

\begin{defn}
A \emph{marked surface} is an oriented surface $S$ together with a set $P$ of punctures and a subset $M\subset \partial S$ of boundary marked points, such that every boundary component contains at least one marked point. A \emph{special point} on a marked surface is one which is either a boundary marked point or a puncture (we shall allow for this abuse of notation, as it is often convenient to treat punctures as points on $S$). We denote the set of special points by $V = M \sqcup P$.
\end{defn}

\begin{defn}
Given a marked surface $S$, we denote by $\Diffeo^+(S)$ the group of diffeomorphisms of $S$ which preserve its orientation, as well as the sets of marked points and punctures. We write $\Diffeo_0^+(S)$ for the connected component of the identity in~$\Diffeo^+(S)$. The \emph{mapping class group} of $S$ is the quotient
$$
\Gamma_S = \Diffeo^+(S)/\Diffeo_0^+(S).
$$
\end{defn}

\begin{defn}
An \emph{arc} on a marked surface $S$ is a curve $a \colon [0,1] \rightarrow S$ satisfying the following conditions:
\begin{itemize}
	\item $a(t_1) = a(t_2)$ for $t_1 \ne t_2$ implies $\hc{t_1,t_2} = \hc{0,1}$;
	\item $\partial a \subset V$ and $(a \smallsetminus \partial a) \cap V = \varnothing$;
	\item $a$ does not bound an unpunctured monogon.
\end{itemize}
A \emph{loop at $v \in V$} is an arc $a$ with $\partial a=\{v\}$.
\end{defn}

We shall only consider arcs up to isotopy relative to $V$, and refer to their isotopy classes as arcs as well. In particular, an arc parallel to a boundary arc is identified with it.

\begin{defn}
Two arcs are \emph{compatible} if they do not intersect in $S \smallsetminus V$. An \emph{ideal triangulation} of a marked surface $S$ is a maximal collection of distinct, pairwise compatible arcs. We assume that every connected component of $S$ contains a special point, and that none of them is a sphere with one or two punctures, an unpunctured monogon, or an unpunctured digon, cf.~\cite[Definition~2.1]{FST08}. Then the arcs of a triangulation cut the surface $S$ into \emph{ideal triangles} and are often referred to as \emph{edges.} An edge $e$ of a triangle is \emph{boundary} if $e \subset \partial S$, and \emph{internal} otherwise.
\end{defn}

Ideal triangulations are always considered up to isotopy. In what follows, we  will often write ``triangulation'' instead of ``ideal triangulation''.

\begin{defn}
A triangle is \emph{self-folded} if two of its edges coincide, in which case we refer to them as a \emph{folded} arc. A triangulation $\tri$ is \emph{$v$-regular}, for $v\in V$, if no folded arc of $\tri$ is incident to $v$, and is \emph{regular} if it contains no self-folded triangles. A marked surface $S$ is \emph{admissible} if it admits a regular triangulation.
\end{defn}

From now on, all marked surfaces are assumed to be admissible.

\subsection{Ptolemy groupoids}

\begin{defn}
Let $S$ be a marked surface with a triangulation $\tri$, and $e$ be an internal edge in $\tri$ which is not folded. We say that the triangulation $\tri'$ is related to $\tri$ by a \emph{flip} $F_e$ at $e$ if $\tri'$ is obtained from $\tri$ by replacing $e$ with the other diagonal of the unique 4-gon containing $e$ as a diagonal.
\end{defn}

\begin{defn}
The \emph{Ptolemy complex} $\Pt_2(S)$ of a marked surface $S$ is a 2-groupoid, whose objects are ideal triangulations,\footnote{Our definition of the Ptolemy complex differs from the one given in~\cite{Tes07}, where the objects are ideal triangulations whose triangles are numbered and have a marked corner.} 1-morphisms are sequences of flips, and 2-morphisms are compositions of
\begin{itemize}
\item \emph{bigons:} $F_e^2 = \Id$;
\item \emph{4-gons:} $F_e F_f = F_f F_e$, where $e$ and $f$ are not sides of a common triangle;
\item \emph{pentagons:} $F_e F_f F_e F_f F_e = \Id$, where $e,f$ are two diagonals of a pentagon.
\end{itemize}
In the description of 2-morphisms above we always denote a diagonal and its image after a flip by the same letter.
\end{defn}

\begin{defn}
The \emph{Ptolemy groupoid} $\Pt(S)$ is the 1-truncation of the Ptolemy complex. In other words, $\Pt(S)$ is the category whose objects are ideal triangulations, and morphisms are the isomorphism classes of $1$-morphisms in~$\Pt_2(S)$. 
\end{defn}

\begin{prop}[\cite{Har86, Pen87}]
The Ptolemy complex is connected and simply connected:
\begin{enumerate}
\item for any pair of objects, $\tri_1,\tri_2$, there exists a 1-morphism $F \colon \tri_1 \to \tri_2$;
\item for any pair of 1-morphisms, $F,F' \colon \tri_1 \to \tri_2$, there exists a 2-morphism $\Phi \colon F \Rightarrow F'$.
\end{enumerate}
\end{prop}

\begin{cor}
The Ptolemy groupoid is connected and thin: there exists a unique morphism between any pair of objects.
\end{cor}

\begin{defn}
\label{defn:eye}
Let $p \in P$ be a puncture in a marked surface~$S$. We say that a triangulation $\tri$ of $S$ is \emph{$p$-isolating} if exactly two arcs of $\tri$ are incident to $p$, neither of which is a loop. Glued along these arcs, the two triangles adjacent to them form a punctured disk with 2 special points on its boundary. We will refer to the disk as an \emph{eye} with the \emph{pupil} $p$, or a \emph{$p$-eye} for brevity. We call an edge of an eye \emph{inner} if it is incident to the pupil and \emph{outer} otherwise.
\end{defn}

Let $S$ be a marked surface, and $S^p$ be one obtained from $S$ by adding an extra puncture~$p$. Every $p$-isolating triangulation $\tri^p$ of $S^p$ gives rise to a triangulation $\tri$ of $S$ by collapsing the $p$-eye onto a single edge, that is, by forgetting $p$ along with the two edges incident to it and identifying the 2 outer edges of the $p$-eye which now bound a disk. If $\tri$ is obtained from $\tri^p$ by collapsing a $p$-eye onto the edge $e$, we say that $\tri^p$ is \emph{subordinate} to the pair $(\tri,e)$ and to the triangulation~$\tri$. Conversely, given a triangulation $\tri$ of $S$ with a choice of distinguished edge $e$, we can produce a $p$-isolating triangulation of $S^p$ subordinate to $\tri$ by replacing $e$ with a $p$-eye. Note that the pair $(\tri,e)$ does not determine $\tri^p$ in general: dragging $p$ around a loop in $S\setminus V$ gives another $p$-isolating triangulation subordinate to the same pair. In what follows, we will abuse notation and denote a non-distinguished edge of $\tri$ and the corresponding edge of $\tri^p$ by the same symbol.

\begin{figure}[h]
\begin{tikzpicture}[every node/.style={inner sep=0.5, thick, circle}, x=0.5cm, y=0.5cm, thick]

\def\n{2.5}
\def\Rad{2.8*\n}

\begin{scope}[shift={(-270:\Rad)}]
	\draw (-150:\n) to (-30:\n) to (90:\n) to (-150:\n);
	\draw (0,0) to (-150:\n);
	\draw (0,0) to (-30:\n);
	\draw (0,0) to (90:\n);
	\fill (0,0) circle (2pt);
	\fill (-150:\n) circle (2pt);
	\fill (-30:\n) circle (2pt);
	\fill (90:\n) circle (2pt);
\end{scope}

\begin{scope}[shift={(-342:\Rad)}]
	\draw (-150:\n) to (-30:\n) to (90:\n) to (-150:\n);
	\draw (-30:\n) to [out=175, in=-115, looseness=2] (90:\n);
	\draw (0,0) to (-30:\n);
	\draw (0,0) to (90:\n);
	\fill (0,0) circle (2pt);
	\fill (-150:\n) circle (2pt);
	\fill (-30:\n) circle (2pt);
	\fill (90:\n) circle (2pt);
\end{scope}

\begin{scope}[shift={(-54:\Rad)}]
	\draw (-150:\n) to (-30:\n) to (90:\n) to (-150:\n);
	\draw (-30:\n) to [out=175, in=-115, looseness=2] (90:\n);
	\draw (0,0) to (90:\n);
	\draw (90:\n) .. controls +(-110:\n*1.6) and +(-70:\n*1.6) .. (90:\n);
	\fill (0,0) circle (2pt);
	\fill (-150:\n) circle (2pt);
	\fill (-30:\n) circle (2pt);
	\fill (90:\n) circle (2pt);
\end{scope}

\begin{scope}[shift={(-126:\Rad)}, xscale=-1]
	\draw (-150:\n) to (-30:\n) to (90:\n) to (-150:\n);
	\draw (-30:\n) to [out=175, in=-115, looseness=2] (90:\n);
	\draw (0,0) to (90:\n);
	\draw (90:\n) .. controls +(-110:\n*1.6) and +(-70:\n*1.6) .. (90:\n);
	\fill (0,0) circle (2pt);
	\fill (-150:\n) circle (2pt);
	\fill (-30:\n) circle (2pt);
	\fill (90:\n) circle (2pt);
\end{scope}

\begin{scope}[shift={(-198:\Rad)}, xscale=-1]
	\draw (-150:\n) to (-30:\n) to (90:\n) to (-150:\n);
	\draw (-30:\n) to [out=175, in=-115, looseness=2] (90:\n);
	\draw (0,0) to (90:\n);
	\draw (0,0) to (-30:\n);
	\fill (0,0) circle (2pt);
	\fill (-150:\n) circle (2pt);
	\fill (-30:\n) circle (2pt);
	\fill (90:\n) circle (2pt);
\end{scope}

\foreach \a/\b in {-270/-342, -342/-54, -54/-126, -126/-198, -198/-270}
	\draw ($(\a:\Rad)!.36!(\b:\Rad)$) -- ($(\a:\Rad)!.64!(\b:\Rad)$);

\end{tikzpicture}
\caption{Pentagon for self-folded triangles.}
\label{fig:reg}
\end{figure}
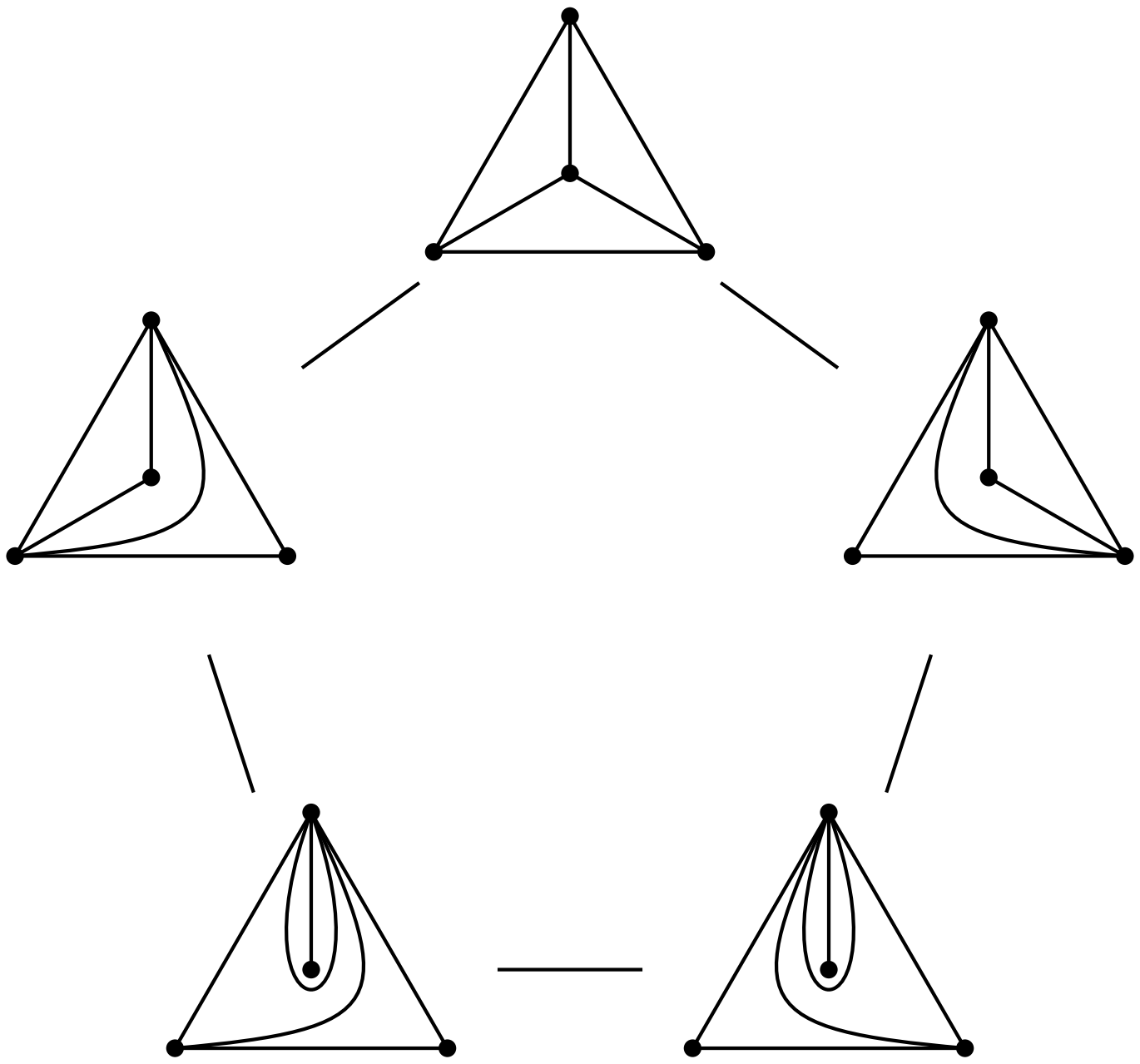

\begin{defn}
\label{defn:eyeroll}
An \emph{eye-roll} is a flip at one of the outer edges of an eye followed by a flip at one of its inner edges, see the top three triangulations in Figure~\ref{fig:reg}. An eye-roll of a $p$-eye is called a $p$-eye-roll.
\end{defn}

A $p$-eye-roll turns a triangulation subordinate to $(\tri,e)$ into one subordinate to $(\tri,f)$, where $e,f$ are two sides of the same triangle $t \in \tri$. Note that $p$-eye-rolls preserve the set of $p$-isolating triangulations.

\begin{lemma}
\label{lem:eyerolls}
Any two $p$-isolating triangulations of $S^p$ subordinate to the same triangulation of $S$ are connected by a sequence of $p$-eye-rolls.
\end{lemma}

\begin{proof}
Let $\tri^p_1$, $\tri^p_2$ be two $p$-isolating triangulations of~$S^p$. First, let us assume that both triangulations are subordinate to the same pair $(\tri,e)$. In that case, there exists an isotopy $\gamma_t$ of $S$, such that $\gamma_1(\tri^p_1) = \tri^p_2$ and $\gamma_t(v) \equiv v$ for any $v \in V$. Set $p_t = \gamma_t(p)$, so that $p_t$, $t \in [0,1]$, is a smooth curve in $S\setminus V$ with $p_0=p_1=p$. Let us superimpose the curve $p_t$ with the triangulation $\tri$ of~$S$. We may assume that the number of intersection points is minimal within the homotopy class of $p_t$, and label those points by $p_{t_i}$, so that $0 = t_0 < t_1 < \dots < t_n=1$, and $p_0=p_1 \in e$. To each $i=1, \ldots, n$ we now associate a $p$-eye-roll across the triangle of $S^p$ which upon collapsing the $p$-eye descends to the one of $S$ containing the segment $[p_{t_{i-1}}, p_{t_i}]$. This eye-roll has the effect of dragging $p$ along that segment. Hence, the resulting sequence of $p$-eye-rolls transforms $\tri^p_1$ into~$\tri^p_2$.

Now, let the two triangulations of $S^p$ be subordinate to the same triangulation of $S$, but possibly to different edges $e_1 \ne e_2$. Choose a smooth curve $p_t \in S\setminus V$, such that $p_0 \in e_1$, $p_1 \in e_2$. Using the same recipe as before, we obtain a sequence of $p$-eye-rolls that transforms $\tri^p_1$ into a triangulation of $S^p$, which is subordinate to $(\tri,e_2)$, but may differ from $\tri^p_2$ by an isotopy. Therefore, by the above, there exists the desired sequence of $p$-eye-rolls.
\end{proof}

\begin{cor}
Any two $p$-isolating triangulations are connected by a sequence of $p$-eye-rolls and flips outside of a $p$-eye.
\end{cor}

\begin{proof}
Let $\tri^p_1$, $\tri^p_2$ be a pair of $p$-isolating triangulations subordinate to triangulations $\tri_1 \ne \tri_2$ of~$S$. Recall that $\Pt(S)$ is connected, hence there exists a sequence of flips transforming $\tri_1$ into~$\tri_2$. We lift this sequence to a sequence of flips and $p$-eye-rolls on $S^p$ as follows. Let $\tri^p$ be subordinate to $(\tri,e)$. Then a flip at an edge $f \ne e$ of $\tri$ lifts to a flip outside of the $p$-eye, whereas a flip at $e$ can be lifted to a composition of a $p$-eye-roll and a flip outside the $p$-eye. In this way we obtain a sequence of eye-rolls and flips outside the eye, which transforms $\tri^p_1$ into a triangulation of $S^p$ subordinate to $\tri_2$, and finish the proof by applying Lemma~\ref{lem:eyerolls}.
\end{proof}

\begin{lemma}
\label{lem:p-reg}
Any two $p$-regular triangulations are connected by a sequence of flips, each between $p$-regular triangulations.
\end{lemma}

\begin{proof}
Consider a pair of $p$-regular triangulations $\tri_1,\tri_2$ connected by a sequence of flips. Assume that in the sequence there appears a triangulation $\tri$, with a self-folded triangle whose folded arc is incident to~$p$. Denote by $l$ the loop bounding this triangle, and by $v$ the puncture inside it. The self-folded triangle can only be created by a flip at an inner edge of a $v$-eye, and destroyed by flipping at~$l$. Hence, the sequence contains a stretch of flips starting with a flip at an inner edge of the $v$-eye, ending with the flip at $l$, and otherwise consisting of flips outside the self-folded triangle. Drop its first and last flips and replace each triangulation in between by its flip at $l$, which has a $v$-eye in place of the self-folded triangle. Each flip of the stretch then either commutes with the flip at $l$, or is at an outer edge of the eye and becomes an eye-roll, see Figure~\ref{fig:reg}. This removes one stretch and creates no other. Repeating this for every such stretch gives the required sequence.
\end{proof}

\begin{cor}[{cf.~\cite[Proposition~2.7]{LF16}}]
\label{cor:reg}
Any two regular triangulations of $S$ are connected by a sequence of flips, each between regular triangulations.
\end{cor}

\begin{proof}
Apply the proof of Lemma~\ref{lem:p-reg} to every stretch with a self-folded triangle.
\end{proof}

\subsection{Enhanced Ptolemy groupoids}

\begin{defn}
Let $\Gamma$ be a group acting on a groupoid $\mathrm{G}$ via endofunctors $A_\gamma$, $\gamma \in \Gamma$. The \emph{enhancement} of $\Grm$ by $\Gamma$ is the groupoid  $\widehat\Grm$ whose objects are the same as those of $\Grm$, and morphisms $\Mor(o_1,o_2)$ between objects $o_1$ and $o_2$ are the formal compositions $A_\gamma F$, where $F \in \Mor(o_1,A_\gamma^{-1}(o_2))$. Composition in $\widehat\Grm$ is defined by
$$
A_{\gamma_2} F_2 \circ A_{\gamma_1} F_1 =  A_{\gamma_2 \gamma_1} A_{\gamma_1}^{-1}(F_2) F_1,
$$
where $F_1 \in \Mor(o_1,A_{\gamma_1}^{-1}(o_2))$ and $F_2 \in \Mor(o_2,A_{\gamma_2}^{-1}(o_3))$.
\end{defn}

We apply this construction to the natural action of the mapping class group $\Gamma_S$ on~$\Pt(S)$ via endofunctors. Namely, an element $\gamma \in \Gamma_S$ acts via an endofunctor $A_\gamma$ defined by $A_\gamma(\tri) = \gamma(\tri)$ and $A_\gamma(F_{\tri_2,\tri_1}) = F_{\gamma(\tri_2), \gamma(\tri_1)}$, where $F_{\tri_2,\tri_1}$ is the unique morphism between $\tri_1$ and~$\tri_2$. This action of $\Gamma_S$ evidently descends from one on the Ptolemy complex.

\begin{defn}
The \emph{enhanced Ptolemy groupoid} $\widehat\Pt(S)$ is the enhancement of the Ptolemy groupoid $\Pt(S)$ by the mapping class group~$\Gamma_S$.
\end{defn}

\begin{cor}
For any object $\tri$ of $\widehat\Pt(S)$, we have an isomorphism
$$
\Gamma_S {}\simeq{} \Aut(\tri) {}={} \pi_1\big(\widehat\Pt(S)\big), \qquad \gamma \longmapsto A_\gamma F_{\gamma^{-1}(\tri),\tri}.
$$
\end{cor}

\subsection{Cutting and gluing functors}
\label{sec:cut-glue}

\begin{defn}
A simple closed curve $c$ in $S \smallsetminus V$ is \emph{essential} if it bounds neither a disk nor a once-punctured disk. We say that a loop $a$ of a triangulation $\tri$ of $S$ is a \emph{shadow} of an essential simple closed curve $c$ if one of the two boundary components of a regular neighborhood of $a$ in $S$ is isotopic to $c$ in $S \smallsetminus V$. An ideal triangulation $\tri$ of $S$ is called \emph{$c$-admissible} if it contains a shadow of~$c$.
\end{defn}

In any given triangulation, an essential simple closed curve $c$ can have at most 2 shadows. If $c$ has two shadows, they bound a cylinder $C \subset S$, whose core is isotopic to~$c$.

\begin{defn}
An essential simple closed curve $c$ is said to be \emph{isolated} in a triangulation $\tri$ if the latter contains two shadows of~$c$. We call the cylinder $C \subset S$ bounded by them an \emph{isolating cylinder} of $c$, and refer to $\tri$ as a $c$\emph{-isolating triangulation} of~$S$.
\end{defn}

\begin{defn}
Given an essential simple closed curve $c \subset S$ we define the \emph{$c$-admissible Ptolemy groupoid} as the full subgroupoid 
$$
\Pt_c(S) \subset \Pt(S),
$$
whose objects are $c$-admissible ideal triangulations of~$S$. We write $\Gamma_{S;c}$ for the stabilizer in $\Gamma_S$ of the isotopy class of~$c$, and $\widehat\Pt_c(S)$ for the $\Gamma_{S;c}$-enhanced groupoid~$\Pt_c(S)$.
\end{defn}

Now, let $S^c$ be a possibly disconnected marked surface, and $c_\pm$ be a pair of boundary components of $S^c$, each containing a single marked point $m_\pm \in c_\pm$. Given an orientation-compatible diffeomorphism $\phi \colon c_+ \to c_-$ such that $\phi(m_+) = m_-$, we consider an oriented surface $S$ obtained from $S^c$ by identifying $c_+$ and $c_-$ along $\phi$, and forgetting the identified marked points~$m_\pm$. We denote by $c\subset S$ the curve obtained as the common image of the~$c_\pm$. Note that every essential simple closed curve $c$ in a marked surface $S$ arises this way. Indeed, cutting $S$ along $c$ and marking a point on each of the two new boundary components gives a surface $S^c$, and its admissibility follows from~\cite[Lemma~2.13]{FST08}. We call a triangulation $\tri^c$ of $S^c$ \emph{$c_+$-admissible} if it contains a loop at a special point other than $m_\pm$ that, together with $c_+$, bounds a cylinder with no special point in its interior, and define \emph{$c_-$-admissible} in the same way. We call $\tri^c$ \emph{$c_\pm$-admissible} if it is $c_+$- or $c_-$-admissible, and \emph{$c_\pm$-isolating} if it is both. Let $\Pt_{c_\pm}(S^c)$ be the full subgroupoid of $\Pt(S^c)$ whose objects are the $c_\pm$-admissible triangulations of~$S^c$.

Let $\Gamma_{S^c;c_\pm}\subset\Gamma_{S^c}$ be the subgroup of classes which preserve $c_+\cup c_-$, possibly exchanging $c_+$ and~$c_-$. Every such class has a representative compatible with the gluing along $\phi$, unique up to isotopy through such representatives, so gluing induces a homomorphism $\Gamma_{S^c;c_\pm}\to\Gamma_{S;c}$. It is surjective, since every class in $\Gamma_{S;c}$ has a representative which preserves $c$ and the common image of $m_\pm$, and its kernel is $\langle\tau_{c_+}\tau_{c_-}^{-1}\rangle$, where $\tau_{c_\pm}$ is the Dehn twist along a curve in the interior of $S^c$ parallel to $c_\pm$, see~\cite{FM12}. Note that both $\tau_{c_+}$ and $\tau_{c_-}$ map to the Dehn twist along $c$, as it does not depend on an orientation of~$c$. We set
$$
\Gamma_{S^c;\phi} = \Gamma_{S^c;c_\pm}/\langle\tau_{c_+}\tau_{c_-}^{-1}\rangle\simeq \Gamma_{S;c}.
$$
Let $\Pt_\phi(S^c)$ be the connected thin groupoid whose set of objects is obtained from that of $\Pt_{c_\pm}(S^c)$ by identifying all objects in the same orbit of the cyclic group $\langle\tau_{c_+}\tau_{c_-}^{-1}\rangle$. The group $\Gamma_{S^c;\phi}$ acts on it, and we define $\widehat\Pt_\phi(S^c)$ to be the $\Gamma_{S^c;\phi}$-enhanced groupoid~$\Pt_\phi(S^c)$.

\begin{prop}[{cf.~\cite[Proposition~2.32]{SS25}}]
\label{prop:cut-glue}
For each essential simple closed curve $c \subset S$ we have a pair of mutually inverse \emph{cutting} and \emph{gluing} functors:
\begin{align*}
\Cc_c &\colon \widehat\Pt_c(S) \longra \widehat\Pt_{\phi}(S^c), \\
\Gc_\phi &\colon \widehat\Pt_{\phi}(S^c) \longra \widehat\Pt_c(S).
\end{align*}
\end{prop}

\begin{proof}
Since both groupoids $\Pt_c(S)$ and $\Pt_\phi(S^c)$ are connected and thin, a pair of mutually inverse maps $\Cc_c$ and $\Gc_\phi$ on their objects gives rise to functors as in the statement of the proposition, provided these maps are equivariant with respect to the action of $\Gamma_{S^c;\phi}\simeq\Gamma_{S;c}$. We first define the map~$\Gc_\phi$. Let $\tri^c$ be an object in~$\Pt_{c_\pm}(S^c)$. Without loss of generality we may assume that it is $c_+$-admissible. Let $a_+$ be the corresponding loop, and let $C$ be the cylinder bounded by $c_+$ and~$a_+$. We denote the two arcs inside it by $e_1,e_2$, in such a way that $e_1$ precedes $e_2$ as we go around the marked point $m_+ \in c_+$ in the positive direction defined by the orientation of~$S^c$.  Let us identify the boundary components $c_+$ and $c_-$ along $\phi$, and retract $C$ onto~$a_+$ in such a way that $e_1$ retracts to the marked point of $a_+$, arriving at a triangulation $\tri$ in~$\widehat\Pt_c(S)$. We illustrate this in Figure~\ref{fig:local-gluing-surfaces}, where the diffeomorphism $\phi$ is indicated by horizontal yellow segments connecting the boundary components~$c_\pm$. This procedure yields the same ideal triangulation $\tri$ if the initial one $\tri^c$ is replaced by its image under~$\tau_{c_+}\tau_{c_-}^{-1}$. Hence it descends to a map on objects of $\Pt_\phi(S^c)$ given by $\Gc_\phi(\tri^c) = \tri$. The construction is natural with respect to diffeomorphisms of $S^c$ which preserve $c_+\cup c_-$ and descend to $S$, hence the resulting map is $\Gamma_{S;c}$-equivariant. If $\tri^c$ is $c_\pm$-isolating, then $\tri$ does not depend on which of the two cylinders we retract, since $\phi$ reverses the boundary orientations.

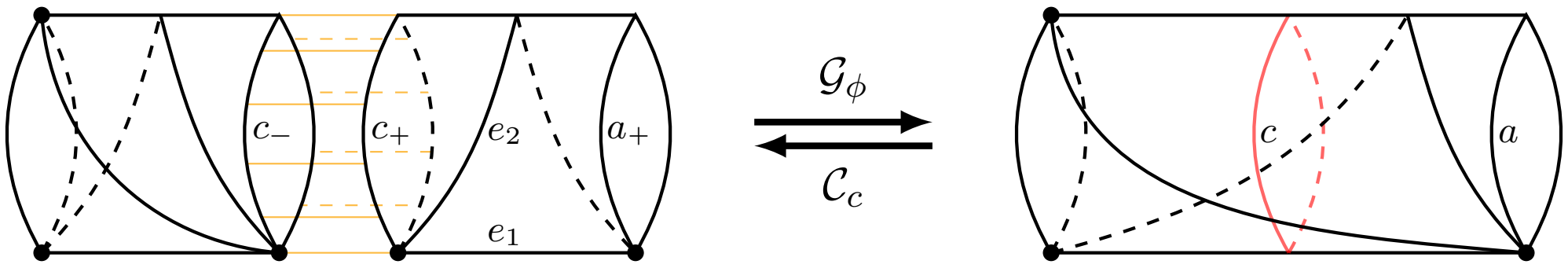
\begin{figure}[h]
\begin{tikzpicture}[every node/.style={inner sep=0, thick, circle}, x=0.5cm, y=0.5cm, thick]

\draw (0,0) to (8,0) to [out=60, in=-60] (8,4) to [out=-120, in=120] (8,0);
\draw[red, dashed,opacity=.6] (4,0) to [out=60, in=-60] (4,4);
\draw[red,opacity=.6] (4,4) to [out=-120, in=120] (4,0);
\draw (8,4) to (0,4) to [out=-120, in=120] (0,0);
\draw[dashed] (0,0) to [out=60, in=-60] (0,4);
\draw[dashed] (0,0) to [out=15, in=-120] (6,4);
\draw (6,4) to [out=-75, in=135] (8,0);
\draw (0,4) to [out=-85, in=175] (8,0);

\fill (0,0) circle (2pt);
\fill (0,4) circle (2pt);
\fill (8,0) circle (2pt);

\node at (7.7,2) {\footnotesize $a$};
\node at (3.65,2) {\footnotesize $c$};

\begin{scope}[shift={(-15,0)}]
\draw[ultra thick, ->] (10,2.2) to (13,2.2);
\draw[ultra thick, <-] (10,1.8) to (13,1.8);
\node at (11.5,2.9) {$\Gc_\phi$};
\node at (11.5,1.1) {$\Cc_c$};
\end{scope}

\begin{scope}[shift={(-32,0)}]

\draw[thin, Dandelion] (19,0) to (21,0);
\draw[thin, Dandelion] (19,4) to (21,4);

\def\Rleft{(19,0) to (21,0) to [out=120,in=-120] (21,4) to (19,4) to [out=-120,in=120] (19,0)}
\def\Rright{(19,0) to (21,0) to [out=60,in=-60] (21,4) to (19,4) to [out=-60,in=60] (19,0)}

\begin{scope}
	\clip\Rleft;
	\draw[thin, Dandelion] (18,0.6) to (22,0.6);
	\draw[thin, Dandelion] (18,1.5) to (22,1.5);
	\draw[thin, Dandelion] (18,2.5) to (22,2.5);
	\draw[thin, Dandelion] (18,3.4) to (22,3.4);
\end{scope}

\begin{scope}
	\clip\Rright;
	\draw[thin, dashed, Dandelion] (18,0.8) to (22,0.8);
	\draw[thin, dashed, Dandelion] (18,1.7) to (22,1.7);
	\draw[thin, dashed, Dandelion] (18,2.7) to (22,2.7);
	\draw[thin, dashed, Dandelion] (18,3.6) to (22,3.6);
\end{scope}

\begin{scope}[shift={(15,0)}]

\draw (0,0) to (4,0) to [out=60, in=-60] (4,4) to [out=-120, in=120] (4,0);
\draw (4,4) to (0,4) to [out=-120, in=120] (0,0);
\draw[dashed] (0,0) to [out=60, in=-60] (0,4);
\draw (0,4) to [out=-85, in=175] (4,0);
\draw[dashed] (0,0) to [out=45, in=-105] (2,4);
\draw (2,4) to [out=-75, in=135] (4,0);

\node at (3.9,2) {\footnotesize $c_-$};

\fill (0,0) circle (2pt);
\fill (4,0) circle (2pt);
\fill (0,4) circle (2pt);

\end{scope}

\begin{scope}[shift={(21,0)}]

\draw (0,0) to (4,0) to [out=60, in=-60] (4,4) to [out=-120, in=120] (4,0);
\draw (4,4) to (0,4) to [out=-120, in=120] (0,0);
\draw[dashed] (0,0) to [out=60, in=-60] (0,4);
\draw (0,0) to [out=45, in=-105] (2,4);
\draw[dashed] (2,4) to [out=-75, in=135] (4,0);

\node at (-.1,2) {\footnotesize $c_+$};
\node at (3.9,2) {\footnotesize $a_+$};
\node at (1.8,.3) {\footnotesize $e_1$};
\node at (1.8,2) {\footnotesize $e_2$};

\fill (4,0) circle (2pt);
\fill (0,0) circle (2pt);

\end{scope}

\end{scope}

\end{tikzpicture}
\caption{Cutting and gluing functors.}
\label{fig:local-gluing-surfaces}
\end{figure}

The inverse map $\Cc_c$ is constructed as follows, see~\cite{SS25} for details. Given a $c$-admissible triangulation $\tri$ of $S$ with a shadow $a$ of $c$, we cut $S$ along~$a$. One of the two copies of $a$ is isotopic to $c$, and becomes, say,~$c_-$. Along the other copy we glue in a cylinder with one marked point on each side, whose other boundary component becomes~$c_+$. We then set $\Cc_c(\tri)=\tri^c$, where the cylinder is triangulated in the unique way such that $\Gc_\phi(\tri^c)=\tri$.
\end{proof}

\section{Quantum cluster varieties}
\label{sec:qcv}

In this section we review the notion of quantum cluster varieties. Our exposition mostly follows that in~\cite{FG09a, FG09b, GS19}.

\subsection{Seeds, quivers, and quantum tori}

We begin by fixing our conventions for seeds and for the quantum tori attached to them.

\begin{defn}
\label{def:seed}
A \emph{seed} consists of the data $\Theta=\hr{\La, (\cdot,\cdot)_\La,\Sm,\Sf}$, where
\begin{itemize}
\item $\La$ is a finite rank lattice;
\item $(\cdot,\cdot)_\La$ is a skew-symmetric bilinear $\mathbb{Z}$-valued form on $\La$;
\item $\mathcal B= \Sm\sqcup \Sf$ is a subset of vectors in $\La$ which forms a $\Z$-basis.
\end{itemize}
The sets $\Sm$ and $\Sf$ are called the \emph{mutable} and \emph{frozen} vectors in $\Lambda$ respectively.
\end{defn}

\begin{remark}
Our definition differs from the one accepted in the literature in the following three ways.
\begin{itemize}
\item We only deal with skew-symmetric quantum cluster algebras, and have incorporated this restriction into the definition of a seed.
\item We do not assume that the set $\mathcal B$ is ordered.
\item While the skew form is usually allowed to take values in $\frac12\Z$ when evaluated on a pair of frozen vectors $v,w\in \Sf$, for the purposes of this paper it will suffice to consider $\Z$-valued skew forms.
\end{itemize}
\end{remark}

Associated to a seed $\Theta$ is a \emph{quantum torus algebra} $\Tbb_\Theta$, defined to be the associative algebra over $\mathbb{Z}[q^{\pm1}]$ spanned by the symbols $\left\{Y_{\lambda}\,|\,\lambda\in\Lambda\right\}$ with multiplication rule
$$
q^{(\lambda,\mu)}Y_{\lambda}Y_{\mu} = Y_{\lambda+\mu}.
$$
Specializing $q=1$ we recover the coordinate ring of the split algebraic torus with character lattice~$\Lambda$. The algebra $\Tbb_\Theta$ does not depend on the data $\mathcal B$ from the seed $\Theta$, but $\mathcal B$ does determine a set of associative algebra generators $\{Y_{v}\,|\,v\in \mathcal B\}$ for $\Tbb_\Theta$ which satisfy the relations
$$
q^{2(v,w)}Y_v Y_w = Y_w Y_v, \quad v,w\in \mathcal B.
$$
The generators $\{Y_v\,|\,v\in \mathcal B\}$ are called the \emph{quantum cluster $\Xc$-variables} associated to the seed~$\Theta$.

To a seed $\Theta$ we can also associate a finite directed graph $Q_\Theta$ without 1- and 2-cycles, referred to as its \emph{quiver}. The set of vertices of this graph is the set of vectors $\mathcal B$, and the signed count of arrows from $v$ to $w$ is encoded by the corresponding value $(v,w)$ of the skew pairing. When drawing the graph $Q_\Theta$ we will use the convention where vertices corresponding to the mutable vectors $\Sm$ are drawn as circles, while those corresponding to the frozen vectors $\Sf$ are  drawn as squares.

Let $\Theta$ be a seed and $v\in \Sm$ a mutable vector. The \emph{mutation of $\Theta$ at vector $v$} is the seed
$$
\mu_v(\Theta)=\hr{\La, (\cdot,\cdot)_\La,\mu_v(\Sm),\mu_v(\Sf)}
$$
with identical lattice and skew form, where
$$
\mu_v(w)=
\begin{cases}
-v &\text{if} \; w=v, \\
w + \max\{(w,v),0\} v &\text{if} \; w\neq v.
\end{cases}
$$
It is straightforward to see that the quiver of the mutated seed~$\mu_v(\Theta)$ is isomorphic to the one obtained from $Q_\Theta$ by applying the combinatorial Fomin--Zelevinsky mutation rule~\cite{FZ02} at the vertex~$v$.

We define a \emph{linear seed isomorphism} between two seeds $\Theta_1,\Theta_2$ as a lattice isomorphism $\sigma \colon \Lambda_1\rightarrow\Lambda_2$ which maps 
$\mathcal B(\Theta_1)$ bijectively to $\mathcal B(\Theta_2)$, preserving the mutable and frozen subsets, and is an isometry of skew forms: 
\begin{align}
\label{eq:isometry}
(\lambda,\mu)_{\La_1} = (\sigma(\lambda),\sigma(\mu))_{\La_2} \quad\text{for all}\quad \lambda,\mu\in \Lambda_1.
\end{align}
By~\eqref{eq:isometry}, a linear seed isomorphism $\sigma\colon\Theta_1\rightarrow \Theta_2$ induces an isomorphism of quantum tori
\begin{align}
\label{eq:tori-iso}
\sigma\colon \Tbb_{\Theta_1}\rightarrow \Tbb_{\Theta_2}, \quad Y_\lambda \mapsto Y_{\sigma(\lambda)}.
\end{align}
Throughout, a linear map of lattices and the monomial map of quantum tori it induces are denoted by the same letter. Note that two seeds related by a linear seed isomorphism produce quivers which are isomorphic as directed graphs.

The \emph{mutation class} of a seed $\Theta$, which we denote by $\bs \Theta$, is the set of all seeds that can be obtained from $\Theta$ by a finite sequence of mutations and linear seed isomorphisms. By the remarks above, this notion also makes sense at the level of quivers, and we similarly denote the mutation class of $Q$ by~$\bs Q$.

\subsection{Compact quantum dilogarithm}

Recall the (compact) quantum dilogarithm function
\beq
\label{eq:compact-qdl}
\Psi_q(Y) = \prod_{m=0}^\infty \frac{1}{1+q^{2m+1}Y} \in \mathbb{Z}((q))[[Y]].
\eeq
It is related to the infinite $q$-Pochhammer symbol by
$$
\Psi_q(Y)  = (-qY;q^2)^{-1}_\infty.
$$
The Taylor coefficients of $\Psi_q(Y)$ are given by series expansions of rational functions of $q$, so we can regard the compact quantum dilogarithm as an element of the ring $\mathbb{Q}(q)[[Y]]$:
$$
\Psi_q(Y) = \sum_{n=0}^\infty \frac{q^nY^n}{(q^2-1)(q^4-1)\cdots (q^{2n}-1)}.
$$
Its reciprocal also has a similar Taylor series:
$$
\Psi_q(Y)^{-1} = \sum_{n=0}^\infty \frac{q^{n^2}Y^n}{(1-q^2)(1-q^4)\cdots (1-q^{2n})}.
$$
In particular, when thought of as an element of $\mathbb{Q}(q)[[Y]]$, the series $\Psi_q(Y)$ satisfies the inversion relation
$$
\Psi_{1/q}(Y) = \frac{1}{\Psi_{q}(Y)}.
$$
It is immediate from the infinite product representation~\eqref{eq:compact-qdl} that the compact quantum dilogarithm satisfies the $q$-difference equation
\beq
\label{eq:q-Gamma}
\Psi_q(q^2Y) = (1+qY)\Psi_q(Y).
\eeq
We also recall two further properties of $\Psi_q$, the \emph{pentagon} and the \emph{$q$-exponential} identities, see~\cite{FK94,Sch53}. Namely, if $UV=q^2VU$ in the ring of noncommutative formal power series with $\mathbb{Q}(q)$-coefficients, then
\begin{align}
\label{eq:qdl-penta}
\Psi_q(U)\Psi_q(V) &= \Psi_q(V)\Psi_q(qVU)\Psi_q(U), \\
\label{eq:qdl-exp}
\Psi_q(V)\Psi_q(U) &= \Psi_q(U+V).
\end{align}
Regarding $U,V$ as generators $Y_u, Y_v$ of a quantum torus, the middle factor in the triple product of~\eqref{eq:qdl-penta} is~$\Psi_q(Y_{u+v})$.

\subsection{Quantum cluster transformations}

Let $\Theta$ be a seed with $v\in \Sm$ a mutable vector, and set $\Theta'=\mu_v(\Theta)$. Write $\Frac(\Tbb_\Theta)$ for the skew fraction field of the Ore domain $\Tbb_\Theta$, see~\cite{BZ05}.
The \emph{quantum cluster $\Xc$-mutation} is the isomorphism 
\beq
\label{eq:def-Xmutation}
\mu^q_v \colon \Frac(\Tbb_{\Theta}) \longra  \Frac(\Tbb_{\Theta}), \qquad f \longmapsto \Psi_q\hr{Y_{-v}} f \Psi_q\hr{Y_{-v}}^{-1}.
\eeq
The fact that conjugation by $\Psi_q\hr{Y_{-v}}$ yields a birational automorphism follows from the integrality of the skew form and the difference equation~\eqref{eq:q-Gamma}. The specialization of~\eqref{eq:def-Xmutation} at $q=1$ gives a birational automorphism of the split algebraic torus which, written in the cluster variables of the seeds $\Theta$ and $\Theta'$, is the classical cluster $\Xc$-mutation at vector~$v$.

\begin{defn}
\label{defn:Laurent-ring}
Let $\Theta=\Theta_0$ be a seed and $\Tbb_\Theta$ the corresponding quantum torus. The \emph{universally Laurent algebra} $\Lbb_\Theta$ based at $\Theta$ is the subalgebra in $\Tbb_\Theta$ consisting of elements $X\in\Tbb_\Theta$ such that for any finite-length sequence of mutable vectors $(v_1,\ldots, v_l)$, where 
$$
v_i \in \Sm(\Theta_{i-1}), \quad \Theta_i = \mu_{v_i}\cdots \mu_{v_1}(\Theta), \quad 1\leq i\leq l,
$$
we have
$$
\mu^q_{v_l}\cdots \mu^q_{v_1}(X)\in \Tbb_{\Theta_l}.
$$
Elements of $\Lbb_\Theta$ are said to be \emph{universally Laurent.}
\end{defn}

A fundamental result is the \emph{invariance of upper bounds} for $\Lbb_\Theta$, which follows from~\cite{BZ05}, see also~\cite{BSS}. It states that an element $f\in \Tbb_\Theta$ lies in $\Lbb_\Theta$ if and only if $f$ remains a Laurent polynomial under each 1-step mutation $\mu^q_v$, $v\in \Sm$. Hence $\Lbb_\Theta\subset\Frac(\Tbb_{\Theta})$ is the intersection of $(|\Sm|+1)$-many quantum tori, or equivalently of $|\Sm|$-many universally Laurent algebras for the seeds $\Theta^{[v]}$ of mutable rank 1 obtained by freezing all vectors except the single one $v \in \Sm$.

\begin{defn}
Let $\Theta,\Theta'$ be a pair of seeds, and $\Tbb_\Theta, \Tbb_{\Theta'}$ the corresponding quantum tori. A \emph{cluster transformation}
$$
\mu \colon \Tbb_\Theta \dashrightarrow \Tbb_{\Theta'}
$$
is an isomorphism $\Frac(\Tbb_\Theta) \simeq \Frac(\Tbb_{\Theta'})$, which can be factored into a composition of quantum cluster mutations and linear seed isomorphisms~\eqref{eq:tori-iso}.
\end{defn}

\begin{defn}
Let $\alpha_1,\alpha_2$ be two finite sequences of mutations and linear seed isomorphisms. We say that they are \emph{parallel} if they share the source and the target, and call them \emph{equivalent} if they induce the same cluster transformation.
\end{defn}

By Definition~\ref{defn:Laurent-ring}, an element of the non-commutative Laurent polynomial ring $\Tbb_\Theta$ is universally Laurent if its image under any finite sequence of quantum cluster mutations remains a (non-commutative) Laurent polynomial. Equivalently, it is universally Laurent if it stays a Laurent polynomial under any cluster transformation. Note that a cluster transformation $\mu \colon \Tbb_\Theta \dashrightarrow \Tbb_{\Theta'}$ defines an isomorphism $\Lbb_\Theta \simeq \Lbb_{\Theta'}$. In particular, if $\Theta = \Theta'$, then $\mu$ is an automorphism of the universally Laurent algebra~$\Lbb_\Theta$.

\subsection{Cluster modular groupoid}

\begin{defn}
\label{def:CMG}
The \emph{cluster modular groupoid} $\Cl_{\bs\Theta}$ has the seed mutation class $\bs \Theta$ as its set of objects and cluster transformations as its morphisms. The \emph{cluster modular group} $\Gamma_\Theta = \pi_1(\Cl_{\bs\Theta})$ is the automorphism group of an object in~$\Cl_{\bs\Theta}$. Any element of the cluster modular group defines an automorphism of the universally Laurent algebra~$\Lbb_\Theta$.
\end{defn}

\begin{remark}
In~\cite{GS18}, the quiver is defined as the data $\mathbf{q} = (\Lambda, (\cdot,\cdot), J,J_0,f)$, where $J$ is a fixed finite set and $f \colon J\rightarrow \Lambda$ is an embedding whose image is a basis of~$\La$. Precomposing $f$ with a permutation of the set $J$, which preserves its \emph{frozen} subset $J_0$, gives rise to a new quiver $\mathbf{q}'$, in general not isomorphic to the original. Such a permutation also induces an isomorphism between the quantum tori associated to the two quivers. In the same paper the authors introduce a groupoid, which we denote $\Cl^{\mathrm{GS}}_\mathbf{q}$, whose objects are quivers reachable from $\mathbf{q}$ by a finite sequence of mutations and permutations. Similarly to Definition~\ref{def:CMG}, morphisms are equivalence classes of finite sequences of mutations and permutations, where two parallel sequences are identified if they induce the same cluster transformation. Given a quiver $\mathbf{q}$ in the sense of~\cite{GS18} one can obtain a seed $\Theta= \overline{\mathbf{q}}$ in the sense of Definition~\ref{def:seed} by replacing the triple $J,J_0,f$ by a pair $\Sm=f(J\setminus J_0)$, $\Sf = f(J_0)$ of subsets of~$\La$. Then we obtain a forgetful equivalence of categories
$$
\Cl^{\mathrm{GS}}_\mathbf{q} \simeq \Cl_{\bs{\overline{\mathbf{q}}}}
$$ 
which identifies mutations with mutations, and sends label permutations of~\cite{GS18} to the identity morphism. 
\end{remark}

\section{Cluster varieties from marked surfaces}
\label{sec:seed-surface}

We now review the standard construction of a cluster seed associated to an ideal triangulation of a marked surface, see~\cite{FG06b, FST08}. Given such a triangulation $\tri$, we form the lattice $\Lambda_{\tri}$ given by the free abelian group on the set $\mathrm{Arcs}(\tri)$ of arcs in~$\tri$. We declare $\Sm$ to be the subset of internal arcs, and $\Sf$ to be the subset of boundary arcs. We define a skew pairing $(\cdot,\cdot)_{\tri}$ on $\Lambda_{\tri}$ by specifying its values on pairs of elements of the basis $\mathcal B=\mathrm{Arcs}(\tri)$ as follows. For each non-self-folded triangle $t\in \tri$, define a function $\eps_t \colon \mathcal B^2\rightarrow \mathbb{Z}$ by declaring $\eps_t(a_1,a_2)=1$ if $a_2$ is the successor edge to $a_1$ in $t$ with respect to the counterclockwise cyclic ordering, $\eps_t(a_1,a_2)=-1$ if $a_1$ is the successor edge to $a_2$, and $\eps_t(a_1,a_2)=0$ otherwise. If $t$ is self-folded we set $\eps_t\equiv0$. For an arc $a$, let $\bar a$ be the remaining side of the self-folded triangle if $a$ is folded, and $\bar a=a$ otherwise. We set
$$
(a_1,a_2)_{\tri} = \sum_{t \in \tri}\eps_t(\bar a_1,\bar a_2).
$$
This completes the definition of the seed $\Theta_{\tri}$ associated to an ideal triangulation $\tri$, see Figure~\ref{fig:cyl} for an example. We write $\Lbb_{\tri}=\Lbb_{\Theta_{\tri}}$ for the universally Laurent algebra corresponding to the seed~$\Theta_{\tri}$.

Now let $a$ be a non-folded internal arc of $\tri$, and set $\tri'=F_a(\tri)$. The canonical bijection between the arcs of $\tri$ and $\tri'$ replacing $a$ by the opposite diagonal $a'$ defines a linear map $\fl_a \colon \Lambda_{\tri}\rightarrow\Lambda_{\tri'}$, which is not an isometry in general. Instead, we define a linear map $\sigma_a$ so that
$$
\fl_a = \sigma_a\circ\mu_a.
$$

\begin{lemma}[{\cite[Proposition~4.8]{FST08}}]
\label{lem:flip-seed-iso}
For any non-folded internal arc $a$ of $\tri$, the map $\sigma_a$ is a linear seed isomorphism $\mu_a(\Theta_{\tri})\simeq\Theta_{F_a(\tri)}$.
\end{lemma}

Hence, to a flip at diagonal $a$ we can associate the following morphism in the cluster modular groupoid:
\beq
\label{eq:flip-morphism}
\fl^q_a = \sigma_a\circ\mu^q_a \colon \Theta_{\tri}\rightarrow \Theta_{F_a(\tri)}.
\eeq
On the other hand, any $\gamma\in\Gamma_S$ induces a linear seed isomorphism
$$
\sigma_\gamma \colon \Theta_{\tri} \simeq \Theta_{\gamma(\tri)}
$$
defined by $\sigma_\gamma(a) = \gamma(a)$ for $a \in \mathrm{Arcs}(\tri)$.

\begin{theorem}[\cite{FG06b, FST08, SS25}]
\label{thm:functor}
Let $S$ be a marked surface with an ideal triangulation $\tri_0$ and the corresponding seed~$\Theta_{\tri_0}$. Then there exists a well-defined functor
$$
\widehat\Pt(S) \rightarrow \Cl_{\bs\Theta_{\tri_0}}
$$
which sends a triangulation $\tri$ to the seed $\Theta_{\tri}$, a flip $F_a$ to the morphism $\fl^q_a$, and an element $\gamma\in\Gamma_S$ to the morphism~$\sigma_\gamma$.
\end{theorem}

The main ingredient in the proof of the theorem is the 5-term identity~\eqref{eq:qdl-penta} for the quantum dilogarithm, which ensures that the pentagon relation on morphisms in the Ptolemy groupoid also holds for their image in the cluster modular groupoid. Since $\Pt(S)$ is thin, the functor provides a unique isomorphism $\Lbb_{\tri}\simeq\Lbb_{\tri'}$ for any pair of triangulations $\tri,\tri'$ of~$S$. We write $\Lbb_S$ for the algebra obtained by identifying all $\Lbb_{\tri}$ along these isomorphisms.

\begin{cor}
The functor from Theorem~\ref{thm:functor} defines an action of the mapping class group $\Gamma_S {}\simeq{} \pi_1(\widehat\Pt(S))$ on the universally Laurent algebra $\Lbb_S$ by cluster transformations.
\end{cor}

\section{Filling punctures}
\label{sec:closing}

Let $S$ be an admissible marked surface, and let $S^p$ be obtained from $S$ by adding an extra puncture $p$ in a connected component of $S$ with non-empty boundary. In this section we construct a reduction $\overline\Lbb_{S^p}$ of the universally Laurent algebra of $S^p$, and an isomorphism $\overline\Lbb_{S^p} \simeq \Lbb_S$ equivariant under the mapping classes which fix $p$, see Theorem~\ref{thm:fill}. The construction proceeds in three steps.

First, in any $p$-regular triangulation $\tri^p$ of $S^p$ we introduce a left ideal $I_{\tri^p} \subset \Tbb_{\tri^p}$. Writing $N_{\tri^p}$ for its normalizer, we take the quotient of $N_{\tri^p} \cap \Lbb_{\tri^p}$ by $I_{\tri^p} \cap \Lbb_{\tri^p}$ as our local model for the reduction, and show that flips induce isomorphisms between these local models. Classically, the local model is the coisotropic reduction with respect to the locus where the monodromy around $p$ is trivial, see Remark~\ref{rem:classical-puncture-ideal}. Second, in $p$-isolating charts, we identify the reduced quantum torus with the quantum torus of a triangulation of $S$, and show that this identification is respected by eye-rolls. Third, we prove that it restricts to an isomorphism of universally Laurent algebras, using the invariance of upper bounds in the case where the eye sits on a boundary edge.

\subsection{The puncture ideal}

Let $\tri^p$ be a $p$-regular triangulation of~$S^p$. We start by defining the ideal~$I_{\tri^p}$.

\begin{defn}
Any arc $a \colon [0,1] \to S^p$ contains a pair of open \emph{half-arcs,} the images of $[0,1/2)$ and $(1/2,1]$. A \emph{spoke} is a half-arc incident to~$p$, so that a loop at $p$ is counted twice among the spokes. In what follows, for a half-arc $s$ of $a$ we let~$s$ denote the basis vector $a\in\La_{\tri^p}$. The \emph{spoke sequence} lists all spokes in the clockwise order, starting with a spoke~$s$.
\end{defn}

\begin{defn}
\label{defn:ideal}
Let $(s_1,\ldots,s_d)$ be the spoke sequence with $s_1=s$. Define elements
$$
H_{\tri^p}^{s} = 1 + \sum_{r=1}^{d-1}q^r Y_{s_1}\cdots Y_{s_r}, \qquad
\Omega_{\tri^p} = 1 - q^2Y_{s_1+\cdots+s_d}
$$
of~$\Tbb_{\tri^p}$. We refer to $H_{\tri^p}^{s}$ as the \emph{telescopic generator.} The \textit{puncture ideal} is the left ideal
$$
I_{\tri^p}^{s} = \Tbb_{\tri^p} \ha{H_{\tri^p}^{s}, \Omega_{\tri^p}}.
$$
\end{defn}

\begin{remark}
\label{rem:spoke-sum}
If $(s_1,\ldots,s_d)$ is a spoke sequence in a $p$-regular triangulation, then we have $(s_1+\cdots+s_d,\lambda)=0$ for all $\lambda\in\Lambda_{\tri^p}$ and $\sum_{i<j}(s_i,s_j)=d-2$. Hence $\Omega_{\tri^p}$ lies in the center of $\Tbb_{\tri^p}$, and
$$
q^dY_{s_1}\cdots Y_{s_d}=q^2Y_{s_1+\cdots+s_d}.
$$
Indeed, let $b$ be an arc, which we may assume to be non-folded. Let $\chi_i(b)$ be $1$ if $b$ is $s_i$ or $s_{i+1}$, $-1$ if $b$ is the third side of the triangle at $p$ between $s_i$ and $s_{i+1}$, and $0$ otherwise, where the indices are taken modulo~$d$. Then $(s_i,b)=\chi_i(b)-\chi_{i-1}(b)$, hence
\beq
\label{eq:spoke-degree}
(s_1+\cdots+s_r,b)=\chi_r(b)-\chi_d(b), \qquad 1\le r\le d.
\eeq
Setting $r=d$ we obtain the first claim. The second one follows by taking $b=s_{r+1}$ and summing over $r<d$.
\end{remark}

\begin{lemma}
\label{lem:ideal-spoke}
The puncture ideal $I_{\tri^p}^{s}$ does not depend on the choice of the spoke $s$, hence we can set $I_{\tri^p} = I_{\tri^p}^{s}$.
\end{lemma}

\begin{proof}
Indeed, let $s_0$ be the spoke preceding~$s_1$. By Remark~\ref{rem:spoke-sum}, we have
$$
H_{\tri^p}^{s_0} = qY_{s_0}H_{\tri^p}^{s_1} + \Omega_{\tri^p},
$$ hence $I_{\tri^p}^{s_0}=I_{\tri^p}^{s_1}$. Going once around $p$, we obtain the lemma.
\end{proof}

We compute the telescopic generators in two key examples below.

\begin{example}
\label{ex:noloop}
Suppose $(s_1,\ldots,s_d)$ is a spoke sequence, and there are no loops at~$p$. Then $(s_i,s_j)=\delta_{j,i+1}$ for all $1\le i<j<d$, and the telescopic generator becomes
$$
H_{\tri^p}^{s} = 1+q(Y_{s_1}+Y_{s_1+s_2}+\cdots+Y_{s_1+\cdots+s_{d-1}}).
$$
\end{example}

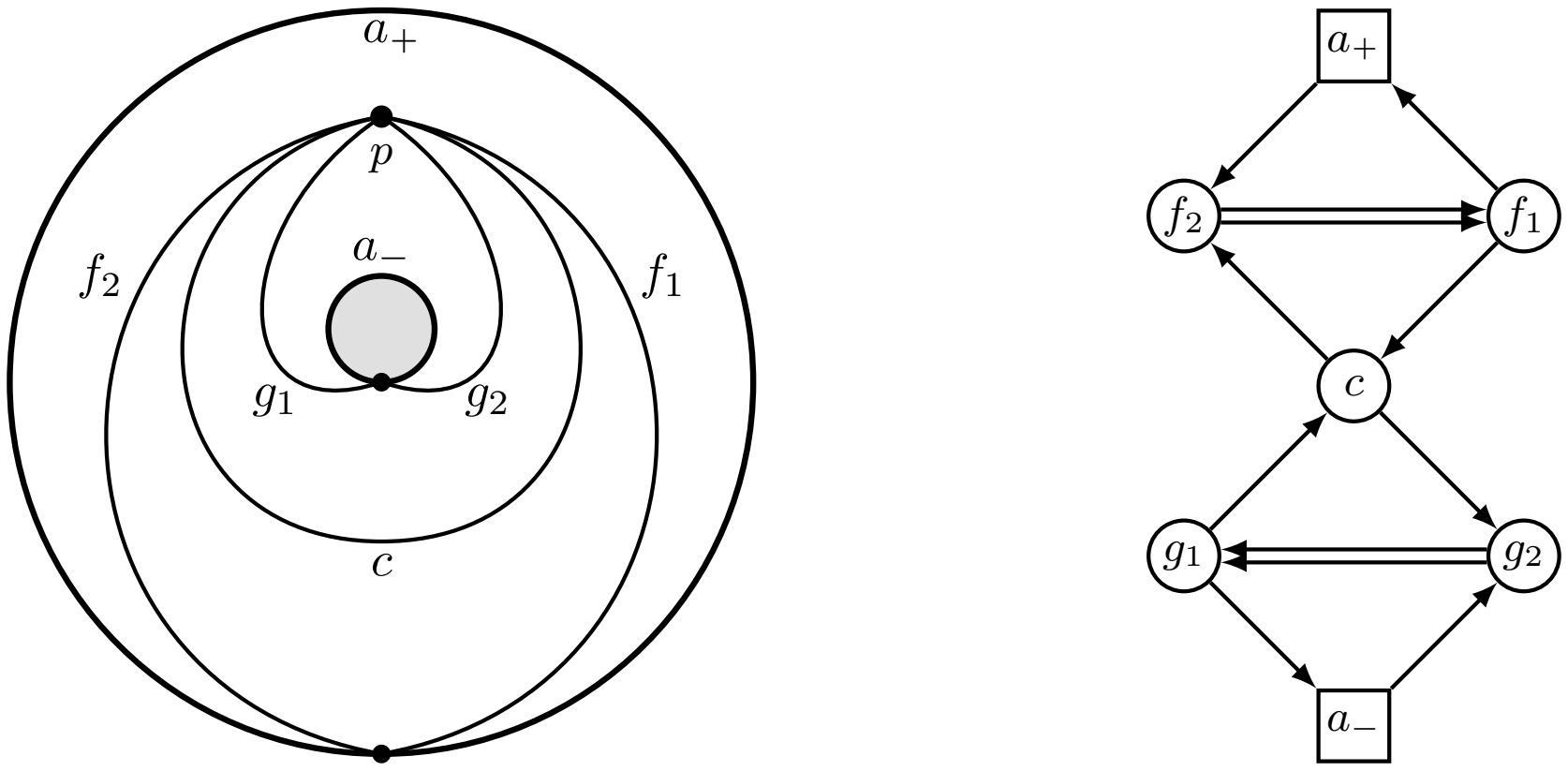
\begin{figure}[h]
\begin{tikzpicture}[scale=0.75]
        \draw[very thick] (0,0) circle (3.5);
        \draw[very thick, fill=black!12] (0,0.5) circle (0.5);

        \draw[thick] (0,2.5) to [out=-170, in=170, looseness=1.5] (0,-3.5);
        \draw[thick] (0,2.5) to [out=-10, in=10, looseness=1.5] (0,-3.5);
        \draw[thick] (0,2.5) .. controls (2.5,2) and (2.5,-1.5) .. (0,-1.5) .. controls (-2.5,-1.5) and (-2.5,2) .. (0,2.5);
        \draw[thick] (0,2.5) .. controls (-1.5,1.5) and (-1.5,-0.5) .. (0,0);
        \draw[thick] (0,2.5) .. controls (1.5,1.5) and (1.5,-0.5) .. (0,0);

        \fill (0,2.5) circle (3pt);
        \fill (0,0) circle (2.5pt);
        \fill (0,-3.5) circle (2.5pt);

        \node at (0,2.1) {\footnotesize $p$};

        \node at (0,1.2) {\small $a_-$};
        \node at (0.1,3.25) {\small $a_+$};
        \node at (0,-1.72) {\small $c$};
        \node at (-2.65,1) {\small $f_2$};
        \node at (2.65,1) {\small $f_1$};
        \node[anchor=south] at (-1,-.5) {\small $g_1$};
        \node[anchor=south] at (1,-.5) {\small $g_2$};
\end{tikzpicture}
\hspace{2.5cm}
\begin{tikzpicture}[thick, x=.6cm, y=.6cm, every node/.style={circle, draw, fill=white, minimum size=5mm, inner sep=0pt, font=\footnotesize}]

      \node (g) at (2,-2)  {$g_2$};
      \node (gp) at (-2,-2)  {$g_1$};
      \node (c) at (0,0) {$c$};
      \node (fp) at (2,2) {$f_1$};
      \node (f)  at (-2,2) {$f_2$};

      \node[rectangle] (cm) at (0,-4)  {$a_-$};
      \node[rectangle] (cp) at (0,4) {$a_+$};

      \draw[->] (g.170) to (gp.10);
      \draw[->] (g.-170) to (gp.-10);

      \draw[->] (f.10) to (fp.170);
      \draw[->] (f.-10) to (fp.-170);

      \draw[->] (cm) -- (g);
      \draw[->] (gp) -- (cm);
      \draw[->] (cp) -- (f);
      \draw[->] (fp) -- (cp);

      \draw[->] (gp) -- (c);
      \draw[->] (c) -- (g);
      \draw[->] (c) -- (f);
      \draw[->] (fp) -- (c);
\end{tikzpicture}
\caption{Triangulation of a punctured cylinder and corresponding quiver.}
\label{fig:cyl}
\end{figure}

\begin{example}
\label{ex:loop}
Consider Figure~\ref{fig:cyl}, and let $s_1$ be the half of $c$ that lies between $g_1$ and $f_2$ as one goes around $p$ in the clockwise direction. Then we have
$$
H_{\tri^p}^{s_1} = 1+qY_c + q^2Y_cY_{f_2} + q^3Y_cY_{f_2}Y_{f_1} + q^4Y_cY_{f_2}Y_{f_1}Y_{c} + q^5Y_cY_{f_2}Y_{f_1}Y_{c}Y_{g_2}.
$$
\end{example}

Recall that the normalizer of a left ideal $I \subset R$ is the largest subring $N_R(I) \subseteq R$ which contains $I$ as a 2-sided ideal. In other words
$$
N_R(I) = \hc{r \in R \mid Ir \subseteq I}.
$$

\begin{defn}
Let $N_{\tri^p} = N_{\Tbb_{\tri^p}}(I_{\tri^p})$ be the normalizer of the ideal $I_{\tri^p}$ in~$\Tbb_{\tri^p}$. Then the \emph{$p$-reduced quantum torus} is
$$
\overline\Tbb_{\tri^p} = \frac{N_{\tri^p}}{I_{\tri^p}}
$$
and the \emph{$p$-reduced universally Laurent algebra} is its subalgebra
$$
\overline\Lbb_{\tri^p} = \frac{N_{\tri^p} \cap \Lbb_{\tri^p}}{I_{\tri^p} \cap \Lbb_{\tri^p}}.
$$
\end{defn}

\begin{remark}
\label{rem:classical-puncture-ideal}
Let us comment on the classical meaning of the puncture ideal. At $q=1$, the torus $\Tbb_{\tri^p}$ becomes the coordinate ring of the cluster chart attached to $\tri^p$ of the moduli space of framed $\mathrm{PGL}_2$-local systems with pinnings on $S^p$, see~\cite{FG06b, GS19}. Let $\gamma$ be a small loop running clockwise around $p$, and let $(s_1,\dots,s_d)$ be the spokes at $p$ in the order in which $\gamma$ crosses them. The monodromy along $\gamma$ preserves the framing line at $p$, and in a suitable basis whose first vector spans this line it takes the form
$$
\mathrm{mon}_\gamma =
\begin{pmatrix} Y_{s_1+\dots+s_d} & H_{\tri^p}^{s_1}  \\ 0 & 1\end{pmatrix}
\in \mathrm{PGL}_2,
$$
see~\cite[Section~9]{FG06b}. Thus the monodromy is unipotent if and only if $\Omega_{\tri^p}=0$, and trivial if and only if in addition $H_{\tri^p}^{s_1}=0$. In other words, at $q=1$ the puncture ideal cuts out the locus of the cluster chart where the monodromy around $p$ is trivial, so that the underlying local system extends across~$p$.

Since $\Omega_{\tri^p}$ is a Casimir, the locus $\{\Omega_{\tri^p}=0\}$ is a Poisson subvariety, and the locus of trivial monodromy is a hypersurface in it, hence coisotropic. The normalizer $N_{\tri^p}$ is the quantum counterpart of the algebra of functions whose Hamiltonian vector fields are tangent to this locus, and $\overline\Tbb_{\tri^p}$ can be viewed as a quantization of the corresponding coisotropic reduction.
\end{remark}

\subsection{Flip equivariance}
\label{sec:flip-invariance}

Here, we show that different $p$-regular triangulations give rise to isomorphic $p$-reduced universally Laurent algebras.

\begin{defn}
\label{defn:ore}
For an edge $e\in\tri^p$ we consider the Ore set $O_e$ generated by the elements $1+q^{2m+1}Y_e$ with $m \in \Z$, the left localization $\Tbb_{\tri^p,e} = \Tbb_{\tri^p}[O_e^{-1}]$ of the quantum torus, and the localized left ideal
$$
I_{\tri^p,e}=\Tbb_{\tri^p,e}I_{\tri^p}.
$$
\end{defn}

\begin{lemma}
\label{lem:saturation}
If an edge $e$ of $\tri^p$ is not an inner edge of a $p$-eye, then $I_{\tri^p,e} \cap \Tbb_{\tri^p} = I_{\tri^p}$. In particular, this holds whenever $F_e(\tri^p)$ is $p$-regular.
\end{lemma}

\begin{proof}
The second statement follows from the first, since the flip at an inner edge of a $p$-eye creates a folded arc at~$p$. To prove the first, note that every element of $I_{\tri^p,e}$ has the form $u^{-1}a$ with $a\in I_{\tri^p}$ and $u$ a product of elements of the Ore set~$O_e$. So it suffices to show that left multiplication by $X=1+cY_e$ is injective on $\Tbb_{\tri^p}/I_{\tri^p}$ for every $0\ne c\in\Z[q^{\pm1}]$.

Since $p$ is a puncture in a connected component of $S$ with non-empty boundary, there exists an edge incident to $p$, which is not a loop. Then at least one of the two remaining sides of a triangle containing it has the same property. Thus, we may choose a non-loop $f \ne e$ incident to $p$, and denote its only spoke at $p$ by~$s_0$. Choose a spoke sequence $(s_1,\ldots,s_d)$ at $p$, with $s_d=s_0$. Note that $s_1$, $s_{d-1}$ cannot both be halves of~$e$. Indeed, for $d=2$ the edge $e$ would be an inner edge of a $p$-eye, which is excluded by assumption. For $d>2$ it would be a loop with both halves next to $f$, hence $(e,f,f)$ would be a self-folded triangle, which contradicts the $p$-regularity of~$\tri^p$. Choose $g \ne e$, so that it contains either $s_1$ or~$s_{d-1}$.

Let $\Tbb_{\tri^p\setminus f} \subset \Tbb_{\tri^p}$ be the subtorus spanned by the monomials in which $Y_f$ does not occur. Then $H=H_{\tri^p}^{s_1}\in \Tbb_{\tri^p\setminus f}$. Modulo $\Omega_{\tri^p}$, the generator $Y_f$ is a unit multiple of $Y_{-(s_1+\cdots+s_{d-1})}$. Since $\Omega_{\tri^p}$ is central, it follows that $\Tbb_{\tri^p\setminus f}\to\Tbb_{\tri^p}/\Tbb_{\tri^p}\Omega_{\tri^p}$ is a ring isomorphism, and $\Tbb_{\tri^p}/I_{\tri^p}\simeq \Tbb_{\tri^p\setminus f}/\Tbb_{\tri^p\setminus f}H$ as left $\Tbb_{\tri^p\setminus f}$-modules.

Grade $\Tbb_{\tri^p\setminus f}$ by the exponent of~$Y_g$. For a non-zero $A\in \Tbb_{\tri^p\setminus f}$, write $A_{\max}$ and $A_{\min}$ for its homogeneous components of the highest and lowest degree, and define its \emph{width} by $w(A) = \deg A_{\max} - \deg A_{\min}$. Since $\Tbb_{\tri^p\setminus f}$ is a domain, we have $w(AB)=w(A)+w(B)$ for $A,B \ne 0$. The degree of $Y_{s_1+\cdots+s_r}$ is the number of halves of $g$ among $s_1,\ldots,s_r$. By the construction of the arc $g$, either $H_{\min}=1$ or $H_{\max}$ is a unit multiple of $Y_{s_1+\cdots+s_{d-1}}$. Therefore, one of the two is a unit, and $w(H)\ge1$. It follows that every non-zero class in $\Tbb_{\tri^p\setminus f}/\Tbb_{\tri^p\setminus f}H$ has a representative $A$ with $w(A)<w(H)$. Indeed, if $w(A)\ge w(H)$ and, say, $H_{\max}$ is a unit, then $A-A_{\max}H_{\max}^{-1}H$ represents the same class, hence non-zero, and has smaller width. Similarly, if $H_{\min}$ is a unit, we replace $A$ with $A-A_{\min}H_{\min}^{-1}H$. We then proceed by induction on~$w(A)$.

Since $f,g \ne e$, the element $X \in \Tbb_{\tri^p\setminus f}$ is homogeneous of degree $0$, so $w(XA)=w(A)$ for $A\ne0$. Suppose multiplication by $X$ annihilates a non-zero class in $\Tbb_{\tri^p\setminus f}/\Tbb_{\tri^p\setminus f}H$, and let $A$ be a representative with $w(A)<w(H)$. Then $XA=BH$ for some $B\ne0$, which yields $w(H) \le w(BH) = w(XA) = w(A) < w(H)$, and we arrive at a contradiction. Hence $X$ acts injectively.
\end{proof}

\begin{lemma}
\label{lem:transport}
Let $\tri^p_1$ and $\tri^p_2 = F_e(\tri^p_1)$ be $p$-regular, and $e'$ be the flip of~$e$. Then
$$
\fl_e^q(I_{\tri^p_1,e}) = I_{\tri^p_2,e'},
$$
where $\fl_e^q$ is the cluster transformation~\eqref{eq:flip-morphism}.
\end{lemma}

\begin{proof}
It suffices to show that under the isomorphism $\fl_e^q \colon \Tbb_{\tri^p_1,e}\simeq\Tbb_{\tri^p_2,e'}$ generators of the ideal $I_{\tri^p_1,e}$ are sent to those of~$I_{\tri^p_2,e'}$. First, observe that in $\tri^p_1$ there exists an angle between two adjacent spokes at $p$ which does not lie in a triangle containing~$e$. Indeed, if all triangles at $p$ contain $e$, then two sides of the square with diagonal $e$ which meet at $p$ are glued either to each other or to the other two sides. The former contradicts the $p$-regularity of $\tri^p_1$ or $\tri^p_2$, and the latter the fact that the connected component of $S$ containing $p$ has non-empty boundary. Now choose the spoke sequence $(s_1,\ldots,s_d)$ of $\tri^p_1$ so that the angle lies between $s_d$ and~$s_1$. Then the angle is also present in~$\tri^p_2$.

By~\eqref{eq:spoke-degree}, we have $(s_1+\cdots+s_r,e)=\chi_r(e)$. If $\chi_r(e)=-1$, then the flip inserts the spoke $e'$ between $s_r$ and $s_{r+1}$, and $\fl_e^q$ splits the term $q^rY_{s_1}\cdots Y_{s_r}$ into two by creating the factor $1+qY_{e'}$. If $s_{r+1}=e$, then the flip removes $s_{r+1}$, and $\fl_e^q$ merges the terms with indices $r$ and $r+1$ into one. All other terms are mapped to monomials. It is now straightforward to check that $\fl_e^q(H_{\tri^p_1}^{s_1})=H_{\tri^p_2}^{s_1}$ and $\fl_e^q(\Omega_{\tri^p_1})=\Omega_{\tri^p_2}$.
\end{proof}

\begin{theorem}
\label{thm:intertwine}
Every morphism of $\Pt(S^p)$ between $p$-regular triangulations $\tri^p_1, \tri^p_2$ induces an isomorphism $\overline\Lbb_{\tri^p_1} \simeq \overline\Lbb_{\tri^p_2}$.
\end{theorem}

\begin{proof}
By Lemma~\ref{lem:p-reg} and Theorem~\ref{thm:functor}, it suffices to treat a single flip $F_e\colon\tri^p_1\to\tri^p_2$ between $p$-regular triangulations. Let $A\in\Lbb_{\tri^p_1}\cap N_{\tri^p_1}$. Then $I_{\tri^p_1,e}A\subseteq I_{\tri^p_1,e}$, and hence $I_{\tri^p_2,e'}\fl^q_e(A)\subseteq I_{\tri^p_2,e'}$ by Lemma~\ref{lem:transport}. Since $\fl^q_e(A)\in\Lbb_{\tri^p_2}$, Lemma~\ref{lem:saturation} gives
$$
I_{\tri^p_2}\fl^q_e(A)\subseteq\Tbb_{\tri^p_2}\cap I_{\tri^p_2,e'}=I_{\tri^p_2}.
$$
Thus, $\fl^q_e$ maps $\Lbb_{\tri^p_1}\cap N_{\tri^p_1}$ into $\Lbb_{\tri^p_2}\cap N_{\tri^p_2}$. Similarly, it maps $\Lbb_{\tri^p_1}\cap I_{\tri^p_1}$ into $\Lbb_{\tri^p_2}\cap I_{\tri^p_2}$. The same holds for the inverse of $\fl^q_e$, so $\fl^q_e$ induces an isomorphism $\overline\Lbb_{\tri^p_1}\simeq\overline\Lbb_{\tri^p_2}$.
\end{proof}

\begin{defn}
Identifying all $\overline\Lbb_{\tri^p}$ along the isomorphisms provided by Theorem~\ref{thm:intertwine}, we obtain the \emph{$p$-reduced universally Laurent algebra} $\overline\Lbb_{S^p}$ of the surface~$S^p$.
\end{defn}

\subsection{The filling isomorphism}

\begin{figure}[h]
\begin{tikzpicture}[x=0.5cm, y=0.5cm, thick]
	\def\n{4}

	\draw (0,\n) to (-\n,0) to (0,-\n) to (\n,0) to (0,\n) to (0,-\n) to [bend left=40] (0,\n) to [bend left=40] (0,-\n);
	\fill (0,0) circle (2pt);

	\node at (-1,0) {\small $e_1$};
	\node at (0.5,-2) {\small $e_2$};
	\node at (2,0) {\small $e_3$};
	\node at (0.5,2) {\small $e_4$};
\end{tikzpicture}
\caption{A $p$-isolating triangulation of a punctured square.}
\label{fig:eye-square}
\end{figure}
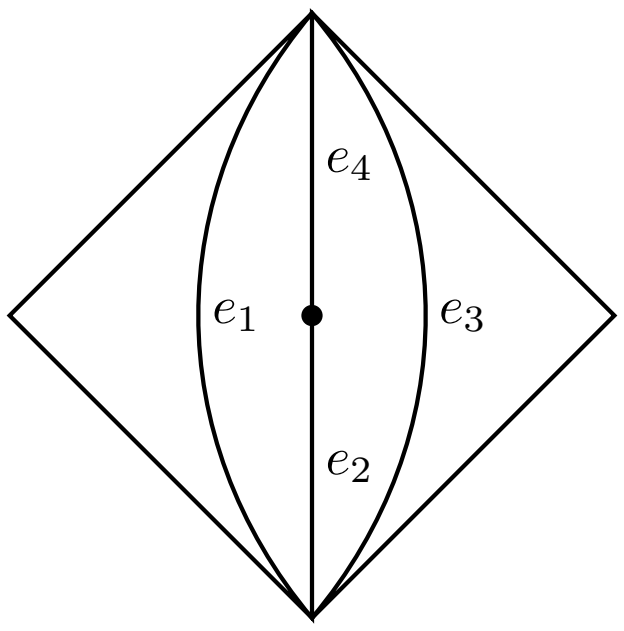

Let $\tri^p$ be a $p$-isolating triangulation of $S^p$ subordinate to a triangulation $\tri$ of~$S$. We now identify its $p$-reduced quantum torus $\overline\Tbb_{\tri^p}$ with~$\Tbb_{\tri}$. Label the edges of the $p$-eye by $e_i$, $i \in \Z/4\Z$, so that $e_2,e_4$ are the inner edges and $(e_i,e_{i+1})=1$, see Figure~\ref{fig:eye-square}. Letting $s_2,s_4$ be the halves of $e_2,e_4$ incident to $p$, we have
$$
H_{\tri^p}^{s_2} = 1+qY_{e_2}, \qquad H_{\tri^p}^{s_4} = 1+qY_{e_4}, \qquad \Omega_{\tri^p} = 1-q^2Y_{e_2+e_4},
$$
and
$$
I_{\tri^p} = \Tbb_{\tri^p} \big\langle H_{\tri^p}^{s_2}, \Omega_{\tri^p}\big\rangle = \Tbb_{\tri^p} \big\langle H_{\tri^p}^{s_2}, H_{\tri^p}^{s_4}\big\rangle.
$$

\begin{defn}
\label{def:degree}
Let $e$ be an arc of a triangulation~$\tri^p$. We call the integer $(\la,e)$ the \emph{$e$-degree} of the monomial~$Y_\la$. It defines a grading $\Tbb_{\tri^p}=\bigoplus_{n\in\Z}\Tbb_n$, so that $\Tbb_n$ is the $q^{2n}$-eigenspace of conjugation by~$Y_e$.
\end{defn}

\begin{lemma}
\label{lem:eye-normalizer}
Let $\tri^p$ be a $p$-isolating triangulation, and $C_{\tri^p} \subset \Tbb_{\tri^p}$ be the joint centralizer of the variables $Y_{e_2},Y_{e_4}$ of the inner edges of its $p$-eye. Then
$$
N_{\tri^p} = C_{\tri^p} + I_{\tri^p}.
$$
\end{lemma}

\begin{proof}
Throughout the proof we drop the subscript~$\tri^p$. The inclusion $C+I\subseteq N$ is immediate. For the converse, grade $\Tbb$ by the $e_2$-degree, and write $A=\sum_nA_n$ with $A_n\in\Tbb_n$ for $A\in\Tbb$. Since $Y_{e_2+e_4}$ is central, we have $C=\Tbb_0$. The generators of $I$ lie in $C$, hence $I$ is a graded ideal. Therefore, for $A \in N$ we have $(1-q^{2n})A_n \in I$, since
$$
(1-q^{2n})A_n=(1+qY_{e_2})A_n-q^{2n}A_n(1+qY_{e_2}).
$$
To see that $A_n\in I$ for $n\neq0$, let $\Lambda'$ be the sublattice spanned by the basis vectors other than $e_2,e_4$. Then any $B\in\Tbb$ can be written uniquely as
$$
B=\sum_{\la'\in\Lambda'}Y_{\la'}u_{\la'}(Y_{e_2},Y_{e_4}), \qquad u_{\la'}\in\Z[q^{\pm1},Y_{\pm e_2},Y_{\pm e_4}],
$$
and $B\in I$ if and only if $u_{\la'}(-q^{-1},-q^{-1})=0$ for all $\la'\in\La'$. Since $\Z[q^{\pm1}]$ has no zero divisors, we have $cB \in I$ if and only if $B \in I$ for any non-zero $c \in \Z[q^{\pm1}]$. Hence, $A\in A_0+I\subseteq C+I$.
\end{proof}

\begin{cor}
\label{cor:laurent-normalizes}
Let $\tri^p$ be a $p$-isolating triangulation of~$S^p$. Then $\Lbb_{\tri^p}\subseteq N_{\tri^p}$, hence
$$
\overline\Lbb_{\tri^p} = \frac{\Lbb_{\tri^p}}{I_{\tri^p}\cap\Lbb_{\tri^p}}.
$$
\end{cor}

\begin{proof}
Once again, we drop the subscript~$\tri^p$. Label the $p$-eye as in Figure~\ref{fig:eye-square}, and grade $\Tbb$ by the $e_2$-degree. For $A\in\Lbb$, we write $A=\sum_nA_n$ with $A_n$ of degree~$n$. By Lemma~\ref{lem:eye-normalizer}, $N=C+I$ with $C=\Tbb_0$, so it suffices to show that $A_n\in I$ for $n\ne0$. Since $Y_{e_2+e_4}$ is central, $A_n$ has $e_4$-degree $-n$. Setting $k=2$ if $n>0$ and $k=4$ if $n<0$, we have
$$
\mu_{e_k}^q(A_n)=A_n\prod_{j=1}^{|n|}\hr{1+q^{1-2j}Y_{-e_k}}^{-1}.
$$
The left-hand side is a Laurent polynomial, since $\mu_{e_k}^q(A)$ is, and conjugation by $\Psi_q(Y_{-e_k})$ preserves the grading. Hence the right-hand side is a Laurent polynomial as well, and $A_n$ is right divisible by $1+q^{-1}Y_{-e_k}=q^{-1}Y_{-e_k}(1+qY_{e_k})$. Therefore $A_n \in I$ as desired.
\end{proof}

\begin{lemma}
\label{lem:torus-iso}
Let $\tri^p$ be a $p$-isolating triangulation of $S^p$ subordinate to the pair $(\tri,e)$, such that $e$ does not belong to a self-folded triangle. Then there exists a \emph{filling isomorphism} of quantum tori
\beq
\label{eq:phi-tri}
\psi_{\tri^p} \colon \Tbb_{\tri} \simeq \overline\Tbb_{\tri^p}.
\eeq
\end{lemma}

\begin{proof}
Label the $p$-eye as in Figure~\ref{fig:eye-square}, and identify the arcs of $\tri^p$ outside it with the arcs of $\tri$ other than~$e$. We now consider the linear map $\iota_{\tri^p}\colon\La_{\tri}\to\La_{\tri^p}$ which sends $e$ to $e_1+e_2+e_3$ and fixes every other arc. Since $e$ does not belong to a self-folded triangle, we have $(e_1+e_2+e_3,b)=(e_1,b)+(e_3,b)=(e,b)$ for every other arc $b$ of $\tri$, so $\iota_{\tri^p}$ is an isometry. Let $R=\Z[q^{\pm1},Y_{\pm e_2},Y_{\pm e_4}]$ and $J=\ha{1+qY_{e_2},1+qY_{e_4}}\subset R$. The assignment $Y_\la\mapsto Y_{\iota_{\tri^p}(\la)}$ induces an isomorphism $R\otimes_{\Z[q^{\pm1}]}\Tbb_{\tri}\simeq C_{\tri^p}$ identifying $J\otimes_{\Z[q^{\pm1}]}\Tbb_{\tri}$ with $C_{\tri^p}\cap I_{\tri^p}$. By Lemma~\ref{lem:eye-normalizer}, we conclude that
\[
\overline\Tbb_{\tri^p}=\frac{N_{\tri^p}}{I_{\tri^p}}=\frac{C_{\tri^p}}{C_{\tri^p}\cap I_{\tri^p}}\simeq\frac{R}{J}\otimes_{\Z[q^{\pm1}]}\Tbb_{\tri}\simeq\Tbb_{\tri}. \qedhere
\]
\end{proof}

\subsection{Eye-roll equivariance}

Here we show that the isomorphisms~\eqref{eq:phi-tri} are equivariant with respect to eye-rolls.

\begin{defn}
\label{def:completion}
Let $e$ be an arc of a triangulation $\tri^p$, and grade $\Tbb_{\tri^p}$ by the $e$-degree. The \emph{completion of $\Tbb_{\tri^p}$ along $e$} is the ring
$$
\widehat{\Tbb}_{\tri^p;e}=\Bigl\{\,\sum_{n\ge n_0}A_n \Bigm| n_0\in\Z,\, A_n\in\Tbb_n\Bigr\}.
$$
If $\tri^p$ is $p$-regular, $\widehat I_{\tri^p;e}=\widehat{\Tbb}_{\tri^p;e}I_{\tri^p}$ is the completed puncture ideal.
\end{defn}

We shall compute mutations modulo the completed puncture ideal. As mutations are defined on $\Frac(\Tbb_{\tri^p})$, we first extend them to a ring which contains both $\Frac(\Tbb_{\tri^p})$ and~$\widehat{\Tbb}_{\tri^p;e}$. Namely, with the grading of Definition~\ref{def:degree}, consider the ring
$$
\mathcal{K}_{\tri^p;e}=\Bigl\{\,\sum_{n\ge n_0}A_n \Bigm| n_0\in\Z,\, A_n\in\Frac(\Tbb_0)\Tbb_n\Bigr\},
$$
which contains~$\widehat{\Tbb}_{\tri^p;e}$. Its non-zero homogeneous elements are invertible, hence so are all its non-zero elements, by expansion into geometric series. Therefore, it contains $\Frac(\Tbb_{\tri^p})$ as well.

\begin{lemma}
\label{lem:rational}
Let $e$ be an arc of a triangulation~$\tri^p$.
\begin{enumerate}
\item If $v\in\La_{\tri^p}$ and $Y_{-v}$ has positive $e$-degree, then conjugation by $\Psi_q(Y_{-v})$ extends $\mu^q_v$ to an automorphism of $\mathcal{K}_{\tri^p;e}$ which restricts to an automorphism of~$\widehat{\Tbb}_{\tri^p;e}$.
\item If $a$ is an arc with $(a,e)=0$, then $\mu^q_a$ extends to an automorphism of $\mathcal{K}_{\tri^p;e}$ which preserves the $e$-degree.
\end{enumerate}
\end{lemma}

\begin{proof}
By~\eqref{eq:q-Gamma}, conjugation by $\Psi_q(Y_{-v})$ multiplies each monomial by a finite product of factors $(1+q^jY_{-v})^{\pm1}$ with $j$ odd. Suppose that $Y_{-v}$ has positive $e$-degree. Then the series $\Psi_q(Y_{-v})^{\pm1}$ lie in $\mathcal{K}_{\tri^p;e}$, since their coefficients lie in $\mathbb{Q}(q)\subset\Frac(\Tbb_0)$. So $\Psi_q(Y_{-v})$ is a unit of $\mathcal{K}_{\tri^p;e}$, and conjugation by it agrees with $\mu^q_v$ on monomials, hence on~$\Frac(\Tbb_{\tri^p})$. As the factors above are units of $\widehat{\Tbb}_{\tri^p;e}$, conjugations by $\Psi_q(Y_{-v})^{\pm1}$ map monomials into~$\widehat{\Tbb}_{\tri^p;e}$. Applied to series term by term, they preserve $\widehat{\Tbb}_{\tri^p;e}$, which proves (1). Now let $v=a$ with $(a,e)=0$. Then the factors above are elements of $\Tbb_{\tri^p,a}$ of degree~$0$. So $\mu^q_a$ preserves the $e$-degree, and we extend it to $\mathcal{K}_{\tri^p;e}$ by applying it to series term by term, which proves (2).
\end{proof}

\begin{lemma}
\label{lem:eyesat}
Let $e$ be an inner edge of the $p$-eye of a $p$-isolating triangulation~$\tri^p$. Then
$$
I_{\tri^p} = \widehat I_{\tri^p;e} \cap \Tbb_{\tri^p}.
$$
\end{lemma}

\begin{proof}
Set $H_k = 1+qY_{e_k}$ for $k=2,4$, so that $I_{\tri^p} = \Tbb_{\tri^p}\ha{H_2,H_4}$. Consider
$$
A = B_2H_2 + B_4H_4, \quad B_i\in \widehat{\Tbb}_{\tri^p;e}.
$$
Since $H_2,H_4$ have $e$-degree $0$, the degree-$n$ component is $A_n = (B_2)_nH_2+(B_4)_nH_4\in I_{\tri^p}$ for every~$n$. If $A\in\Tbb_{\tri^p}$, then $A=\sum_n A_n$ is a finite sum with each $A_n\in I_{\tri^p}$. Thus, $A\in I_{\tri^p}$.
\end{proof}

Let $\rho\colon\tri^p_1\to\tri^p_2$ be an eye-roll between $p$-isolating triangulations subordinate to a regular triangulation $\tri$ of~$S$. It consists of a flip at an outer edge $a$ of the $p$-eye, which replaces $a$ by $a'$, followed by a flip at an inner edge~$e$. We denote by $\mu^q_\rho=\fl^q_e\circ\fl^q_a$ the composition of the cluster transformations of these flips.

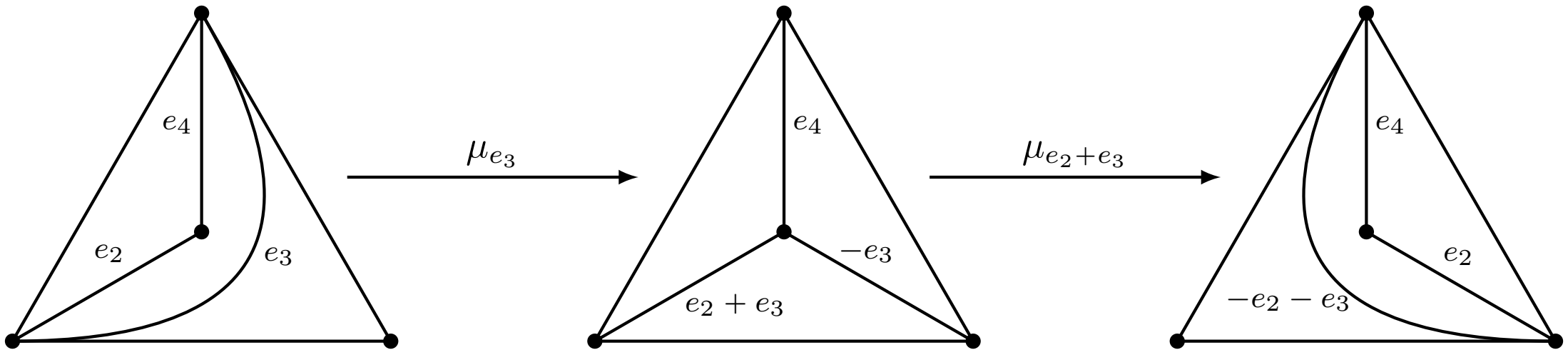
\begin{figure}[h]
\centering
\begin{tikzpicture}[every node/.style={inner sep=0.5, thick, circle}, x=0.45cm, y=0.45cm, thick]

\def\n{4.5}
\def\d{12}

\begin{scope}
	\draw (-150:\n) to (-30:\n) to (90:\n) to (-150:\n);
	\draw (-150:\n) to [out=0, in=-60, looseness=1.7] (90:\n);
	\draw (0,0) to (-150:\n);
	\draw (0,0) to (90:\n);
	\fill (0,0) circle (2pt);
	\fill (-150:\n) circle (2pt);
	\fill (-30:\n) circle (2pt);
	\fill (90:\n) circle (2pt);
	\node at (1.6,-0.5) {\scriptsize $e_3$};
	\node at (-0.5,2.2) {\scriptsize $e_4$};
	\node at (-1.9,-0.45) {\scriptsize $e_2$};
\end{scope}

\draw[->] (0.25*\d,\n/4) to (0.75*\d,\n/4);
\node at (.5*\d,\n/3+.1) {\small $\mu_{e_3}$};

\begin{scope}[shift={(\d,0)}]
	\draw (-150:\n) to (-30:\n) to (90:\n) to (-150:\n);
	\draw (0,0) to (-150:\n);
	\draw (0,0) to (90:\n);
	\draw (0,0) to (-30:\n);
	\fill (0,0) circle (2pt);
	\fill (-150:\n) circle (2pt);
	\fill (-30:\n) circle (2pt);
	\fill (90:\n) circle (2pt);
	\node at (0.5,2.2) {\scriptsize $e_4$};
	\node at (-1,-1.5) {\scriptsize $e_2+e_3$};
	\node at (1.7,-.4) {\scriptsize $-e_3$};
\end{scope}

\draw[->] (1.25*\d,\n/4) to (1.75*\d,\n/4);
\node at (1.5*\d,\n/3+.1) {\small $\mu_{e_2+e_3}$};

\begin{scope}[shift={(2*\d,0)}]
	\draw (-150:\n) to (-30:\n) to (90:\n) to (-150:\n);
	\draw (-30:\n) to [out=180, in=-120, looseness=1.7] (90:\n);
	\draw (0,0) to (90:\n);
	\draw (0,0) to (-30:\n);
	\fill (0,0) circle (2pt);
	\fill (-150:\n) circle (2pt);
	\fill (-30:\n) circle (2pt);
	\fill (90:\n) circle (2pt);
	\node at (0.5,2.2) {\scriptsize $e_4$};
	\node at (1.9,-0.5) {\scriptsize $e_2$};
	\node at (-1.6,-1.4) {\scriptsize $-e_2-e_3$};
\end{scope}

\end{tikzpicture}
\caption{Eye-roll.}
\label{fig:eyeroll}
\end{figure}

\begin{lemma}
\label{lem:sweeproll}
The map $\mu^q_\rho$ extends to an isomorphism $\widehat\Tbb_{\tri^p_1;e}\simeq\widehat\Tbb_{\tri^p_2;a'}$, and for all $A\in\Tbb_{\tri}$ we have
$$
\mu^q_\rho\bigl(\psi_{\tri^p_1}(A)+\widehat I_{\tri^p_1;e}\bigr)=\psi_{\tri^p_2}(A)+\widehat I_{\tri^p_2;a'}.
$$
\end{lemma}

\begin{proof}
It suffices to consider the eye-roll shown in Figure~\ref{fig:eyeroll}, where $a=e_3$ and $e=e_2$. Indeed, up to relabeling, the only other eye-roll is its inverse, and the statement for $\rho$ implies that for~$\rho^{-1}$. We identify the lattice of $\tri^p_2$ with that of $\tri^p_1$ by the composite of the two linear seed isomorphisms in~\eqref{eq:flip-morphism}, so that $a'$ corresponds to $e_2$, and denote both quantum tori by~$\Tbb$. Then the inner edges of the eye are $e_2$ and $e_4$ in both triangulations, so the ideal $I$, the normalizer $N$, the algebra $C$, and the completed ideal $\widehat I_{e_2}$ are the same as well. Moreover, the maps $\iota_{\tri^p_1}$ and $\iota_{\tri^p_2}$ of Lemma~\ref{lem:torus-iso} agree modulo $\Z(e_2-e_4)$, and $Y_{e_2-e_4}\equiv1$ modulo~$I$. Hence $\psi_{\tri^p_1}=\psi_{\tri^p_2}$, and it remains to show that $\mu^q_\rho$ extends to an automorphism of $\widehat\Tbb_{e_2}$ which maps $B+\widehat I_{e_2}$ onto itself for every $B\in N$.

The cluster transformation of the eye-roll is $\mu^q_\rho=\Ad_\Phi$, where, by~\eqref{eq:qdl-exp},
$$
\Phi=\Psi_q(Y_{-e_2-e_3})\Psi_q(Y_{-e_3})=\Psi_q(X), \qquad X=Y_{-e_2-e_3}(1+qY_{e_2}).
$$
The element $X$ is homogeneous of $e_2$-degree $1$, and so are the monomials $Y_{-e_2-e_3}$ and~$Y_{-e_3}$. By Lemma~\ref{lem:rational}, applied to the two factors of $\Phi$, the conjugation $\Ad_\Phi$ is an automorphism of $\widehat{\Tbb}_{e_2}$ which agrees with $\mu^q_\rho$ on~$\Frac(\Tbb)$. Each monomial $Y_\lambda\in C$ satisfies $Y_\lambda X=q^{2(\lambda,e_3)}XY_\lambda$, and therefore
$$
\Ad_\Phi(Y_\lambda)=Y_\lambda \Pi(X),
$$
where $\Pi(X)$ is a product of factors $(1+q^mX)^{\pm1}$ with $m \in \Z$. Because $\Pi(0)=1$ and $X$ lies in $I$, the difference $\Ad_\Phi(B)-B$ lies in $\widehat I_{e_2}$ for every $B\in C$. This applies in particular to the generators of $I$, so $\Ad_\Phi$ maps $I$ into~$\widehat I_{e_2}$. The same argument applies to $\Phi^{-1}$, and hence $\Ad_\Phi(\widehat I_{e_2})=\widehat I_{e_2}$. As $N=C+I$ by Lemma~\ref{lem:eye-normalizer}, we conclude that $\Ad_\Phi(B+\widehat I_{e_2})=B+\widehat I_{e_2}$ for all $B\in N$.
\end{proof}

\begin{cor}
\label{cor:torusroll}
Let $\tri^p$ be a $p$-isolating triangulation subordinate to a regular triangulation of $S$, and $\rho$ be a $p$-eye-roll. Then on $\overline\Lbb_{\tri^p}$ we have
$$
\mu^q_\rho = \psi_{\rho(\tri^p)}\circ\psi_{\tri^p}^{-1}.
$$
\end{cor}

\begin{proof}
Let $\tri^p_1=\tri^p$, $\tri^p_2=\rho(\tri^p)$, and $A\in\Lbb_{\tri^p_1}$. By Corollary~\ref{cor:laurent-normalizes}, $A$ lies in $N_{\tri^p_1}$, and we choose $B\in N_{\tri^p_2}$ which represents $\psi_{\tri^p_2}\psi_{\tri^p_1}^{-1}(A+I_{\tri^p_1})$. By Lemma~\ref{lem:sweeproll}, the difference $\mu^q_\rho(A)-B$ lies in the completed ideal~$\widehat I_{\tri^p_2;a'}$. Since both $\mu^q_\rho(A)$ and $B$ are Laurent polynomials, it lies in $I_{\tri^p_2}$ by Lemma~\ref{lem:eyesat}. Thus, $\mu^q_\rho$ maps the class of $A$ to that of $B$, as claimed.
\end{proof}

\subsection{Filling the puncture}

We are finally ready to prove the main result of the section. We begin with flips outside of the $p$-eye.

\begin{lemma}
\label{lem:outside-flip}
Let $\tri^p$ be subordinate to a pair $(\tri,e)$ with $\tri$ regular, and let $a\ne e$ be a mutable arc of $\tri$ which shares at most one triangle with~$e$. Then $\fl^q_a\circ\psi_{\tri^p}=\psi_{F_a(\tri^p)}\circ\fl^q_a$ on~$\Frac(\Tbb_{\tri})$.
\end{lemma}

\begin{proof}
Label the $p$-eye as in Figure~\ref{fig:eye-square}. As $a$ and $e$ share at most one triangle, $e$ does not belong to a self-folded triangle of $F_a(\tri)$, so $\psi_{F_a(\tri^p)}$ is defined. Since $\fl^q_a$ sends the generators $1+qY_{e_2}$ and $1+qY_{e_4}$ of $I_{\tri^p}$ to those of $I_{F_a(\tri^p)}$, it induces an isomorphism $\Frac(\overline\Tbb_{\tri^p})\simeq\Frac(\overline\Tbb_{F_a(\tri^p)})$. The two sides clearly agree on $Y_b$ for every arc $b\ne e$ of~$\tri$. For $Y_e$, recall that $\psi_{\tri^p}(Y_e)$ is the class of~$Y_{e_1+e_2+e_3}$. As $a$ pairs trivially with $e_2$ and with one of the outer edges $e_1,e_3$, the mutation $\mu_a$ adds the same multiple of $a$ to $e$ and to $e_1+e_2+e_3$, and the statement follows.
\end{proof}

\begin{prop}
\label{prop:boundary-eye}
Let $\tri$ be a regular triangulation of $S$, and let $\tri^p$ be a triangulation of $S^p$ subordinate to a pair $(\tri,e)$, where $e$ is a boundary edge. Then $\psi_{\tri^p}(\Lbb_{\tri})=\overline\Lbb_{\tri^p}$.
\end{prop}

\begin{proof}
Label the arcs of $\tri^p$ as in Figure~\ref{fig:eye-square}, with $e_3$ being a boundary arc.
We first show that the elements of $\psi_{\tri^p}^{-1}(\overline\Lbb_{\tri^p})$ lie in~$\Lbb_{\tri}$. By the invariance of upper bounds, it suffices to check that they stay Laurent under the flip at every mutable arc $a$ of~$\tri$. Since the boundary edge $e$ belongs to a single triangle, Lemma~\ref{lem:outside-flip} and Theorem~\ref{thm:intertwine} yield
$$
\fl^q_a\bigl(\psi_{\tri^p}^{-1}(\overline\Lbb_{\tri^p})\bigr) = \psi_{F_a(\tri^p)}^{-1}(\overline\Lbb_{F_a(\tri^p)}) \subset \Tbb_{F_a(\tri)}.
$$

Conversely, let $A\in\Lbb_{\tri}$. The monomial $Y_{e_2-e_4}$ lies in $C_{\tri^p}$, has $e_1$-degree $-2$, and is congruent to $1$ modulo~$I_{\tri^p}$. Hence, for $n$ large enough, $B=Y_{n(e_2-e_4)}\,\iota_{\tri^p}(A)$ involves only monomials of non-positive $e_1$-degree and represents~$\psi_{\tri^p}(A)$, where $\iota_{\tri^p}(Y_\la)=Y_{\iota_{\tri^p}(\la)}$ as in the proof of Lemma~\ref{lem:torus-iso}. By the invariance of upper bounds, it remains to check that $B$ stays Laurent under the mutation at every mutable arc of $\tri^p$, that is, at $e_1$, $e_2$, $e_4$, and at every mutable arc $a$ of~$\tri$. Since $\mu^q_a$ fixes $Y_{e_2}$ and $Y_{e_4}$ and commutes with $\iota_{\tri^p}$, we get $\mu^q_a(B)=Y_{n(e_2-e_4)}\,\iota_{\tri^p}(\mu^q_a(A))$, which is Laurent as $A\in\Lbb_{\tri}$. Next, $B$ commutes with $Y_{e_2}$ and $Y_{e_4}$, hence is invariant under $\mu^q_{e_2}$ and~$\mu^q_{e_4}$. Finally, by~\eqref{eq:q-Gamma}, $\mu^q_{e_1}$ multiplies each monomial of non-positive $e_1$-degree by a polynomial. Hence $B\in\Lbb_{\tri^p}$, and $\psi_{\tri^p}(A)=B+I_{\tri^p}\in\overline\Lbb_{\tri^p}$.
\end{proof}

\begin{theorem}
\label{thm:equi}
Let $\tri_1,\tri_2$ be regular triangulations of $S$ and $\tri^p_1,\tri^p_2$ triangulations of $S^p$ subordinate to them. Then the square
$$
\begin{tikzcd}
\Lbb_{\tri_1} \arrow[r,"\psi_{\tri^p_1}"] \arrow[d] & \overline\Lbb_{\tri^p_1} \arrow[d] \\
\Lbb_{\tri_2} \arrow[r,"\psi_{\tri^p_2}"] & \overline\Lbb_{\tri^p_2}
\end{tikzcd}
$$
commutes, where the vertical maps are induced by the morphisms of Ptolemy groupoids and the horizontal maps are isomorphisms.
\end{theorem}

\begin{proof}
By Proposition~\ref{prop:boundary-eye}, $\psi_{\tri^p}(\Lbb_{\tri})=\overline\Lbb_{\tri^p}$ when the eye of $\tri^p$ sits on a boundary edge. Now suppose that $\tri_1=\tri_2$ and that $\tri^p_2$ is obtained from $\tri^p_1$ by an eye-roll. By Corollary~\ref{cor:torusroll}, if $\psi_{\tri^p_1}$ maps $\Lbb_{\tri_1}$ onto $\overline\Lbb_{\tri^p_1}$, then $\psi_{\tri^p_2}$ maps it onto $\overline\Lbb_{\tri^p_2}$, and the corresponding square commutes. Composing such squares and using Lemma~\ref{lem:eyerolls}, we conclude that the square of universally Laurent algebras commutes whenever $\tri^p_1, \tri^p_2$ are subordinate to the same triangulation of $S$, and the horizontal arrows are isomorphisms. By Corollary~\ref{cor:reg} it remains to treat the case when $\tri_2=F_a(\tri_1)$ is a flip of $\tri_1$ at a mutable arc~$a$. To that end, by the above we may take $\tri^p_1$ subordinate to $(\tri_1,e)$, where $e$ is a boundary edge, and $\tri^p_2=F_a(\tri^p_1)$. Then both vertical maps are induced by $\fl^q_a$, and the square commutes by Lemma~\ref{lem:outside-flip}.
\end{proof}

By Theorem~\ref{thm:equi}, the isomorphisms $\psi_{\tri^p}\colon\Lbb_{\tri}\simeq\overline\Lbb_{\tri^p}$ define an isomorphism $\psi_p \colon \Lbb_S \simeq \overline\Lbb_{S^p}$. Let $\Gamma_{S^p;p}\subset\Gamma_{S^p}$ be the stabilizer of the puncture $p$, and let $\pi_p \colon \Gamma_{S^p;p}\to\Gamma_S$ be the homomorphism forgetting~$p$. Any $\tilde\gamma\in\Gamma_{S^p;p}$ preserves $p$-regularity and maps puncture ideals to puncture ideals, so by Theorem~\ref{thm:intertwine} the group $\Gamma_{S^p;p}$ acts on $\overline\Lbb_{S^p}$ by cluster transformations.

\begin{theorem}
\label{thm:fill}
Suppose that $p$ lies in a connected component of $S$ with non-empty boundary, and let $\Gamma_{S^p;p}$ act on $\Lbb_S$ through~$\pi_p$. Then the isomorphism
$$
\psi_p \colon \Lbb_{S} \simeq \overline\Lbb_{S^p}
$$
is $\Gamma_{S^p;p}$-equivariant. In particular, the kernel of $\pi_p$ acts trivially on~$\overline\Lbb_{S^p}$.
\end{theorem}

\begin{proof}
Let $\tilde\gamma\in\Gamma_{S^p;p}$ and $\gamma = \pi_p(\tilde\gamma)$. If $\tri^p$ is subordinate to a regular triangulation $\tri$ of $S$, then $\tilde\gamma(\tri^p)$ is subordinate to $\gamma(\tri)$ and $\sigma_{\tilde\gamma}\circ\psi_{\tri^p}=\psi_{\tilde\gamma(\tri^p)}\circ\sigma_\gamma$. By Theorem~\ref{thm:equi}, we have the equality $\tilde\gamma\circ\psi_{\tri^p}=\psi_{\tri^p}\circ\gamma$ of isomorphisms $\Lbb_{\tri}\simeq\overline\Lbb_{\tri^p}$.
\end{proof}

\section{Cutting and gluing}
\label{sec:gluing}

In this section we show how the puncture-filling isomorphism can be used to understand gluing along Coxeter boundaries, that is, boundary components with a single marked point. Let $S^c$ be a marked surface with two such boundaries $c_\pm$, and let $S^p$ be obtained from it by amalgamating $c_+$ with $c_-$ along a diffeomorphism $\phi$ as in Section~\ref{sec:cut-glue}, so that their marked points $m_\pm$ become a puncture~$p$. Let $S$ be obtained from $S^p$ by forgetting $p$, and let $c$ be the image of~$c_\pm$. As before, we assume that the connected component of $S$ containing $c$ has non-empty boundary.

Now let $\tri^c$ be a regular $c_\pm$-isolating triangulation of $S^c$, and let $\tri=\Gc_\phi(\tri^c)$ be the glued triangulation of~$S$.
We also form the triangulation $\tri^p_c$ of $S^p$ with the same arcs as $\tri^c$, where $c_+$ and $c_-$ become a single loop $c$ at~$p$. Both $\tri$ and $\tri^p_c$ are again regular. Near $c$ the latter looks as in Figure~\ref{fig:cyl}, except that $a_\pm$ may be mutable. We use the labels of the figure from now on.

\begin{defn}
\label{def:reduced-cut}
Let $\Lbb^c_{\tri^p_c}\subseteq\Tbb_{\tri^p_c}$ be the universally Laurent algebra of the seed obtained from $\Theta_{\tri^p_c}$ by freezing~$c$. Define the reduced universally Laurent algebra for the cut surface $S^c$ as
$$
\overline\Lbb_{\tri^c} = \frac{\Lbb^c_{\tri^p_c} \cap N_{\tri^p_c}}{\Lbb^c_{\tri^p_c} \cap I_{\tri^p_c}}.
$$
\end{defn}

The inclusion $\Lbb_{\tri^p_c}\subseteq\Lbb^c_{\tri^p_c}$ gives
\begin{equation}
\label{eq:red-in-phi}
\overline\Lbb_{\tri^p_c}=\frac{\Lbb_{\tri^p_c}\cap N_{\tri^p_c}}{\Lbb_{\tri^p_c}\cap I_{\tri^p_c}}\hookrightarrow\frac{\Lbb^c_{\tri^p_c}\cap N_{\tri^p_c}}{\Lbb^c_{\tri^p_c}\cap I_{\tri^p_c}}=\overline\Lbb_{\tri^c}.
\end{equation}
The main technical result of this section, Theorem~\ref{thm:thaw}, is that this inclusion is an isomorphism. In other words, \emph{thawing}~$c$, that is, making it mutable again, does not change the reduced algebra. As a consequence, for any triangulation $\tri^p$ of $S^p$ subordinate to $\tri$ we obtain the \emph{gluing isomorphism}
\begin{equation}
\label{eq:gluing-iso}
\kappa_{\tri^c}\colon\Lbb_{\tri}\simeq\overline\Lbb_{\tri^p}\simeq\overline\Lbb_{\tri^p_c}=\overline\Lbb_{\tri^c},
\end{equation}
where the first isomorphism is $\psi_{\tri^p}$ and the second one comes from Theorem~\ref{thm:intertwine}. By Theorem~\ref{thm:equi} and thinness of $\Pt(S^p)$, the isomorphism $\kappa_{\tri^c}$ does not depend on the choice of~$\tri^p$.

\subsection{Geometric meaning of the gluing}
\label{rem:pgl2-sl2}
Before proving Theorem~\ref{thm:thaw}, let us explain the classical meaning of the ideal $I_{\tri^p_c}$ in Definition~\ref{def:reduced-cut}. At $q=1$ and over $\mathbb C$, the quantum tori become the coordinate rings of toric charts on moduli spaces of framed $\mathrm{PGL}_2$-local systems with pinnings. Let $\mathcal P$ be such a local system on~$S^c$. Since $\mathrm{PGL}_2$ is the automorphism group of $\Pbb^1$, we view $\mathcal P$ as a flat $\Pbb^1$-bundle, so that flags are points of its fibers. Write $P_\pm$ for the fibers at $m_\pm$, and $\ell_\pm\in P_\pm$ for the framing flags. Cutting the circles $c_\pm$ at $m_\pm$, we obtain oriented intervals $J_\pm$ with quotient maps $\nu_\pm\colon J_\pm\to c_\pm$, and $\phi$ lifts to an orientation-reversing map $\tilde\phi\colon J_+\to J_-$.

Recall from~\cite{GS19} that a pinning on $J_\pm$ is an isomorphism of flat bundles $\nu_\pm^*\mathcal P\simeq J_\pm\times\Pbb^1$, which takes the flag $\ell_\pm$ to $0$ at the initial point of $J_\pm$ and to $\infty$ at the terminal one. Identifying the two trivial bundles via $\tilde\phi$ and the involution $z\mapsto-1/z$ of $\Pbb^1$, we obtain an isomorphism
$$
\Phi\colon \nu_+^*\mathcal P \simeq \tilde\phi^*\nu_-^*\mathcal P.
$$
Gluing $\mathcal P$ along $\Phi$ yields a local system on $S^p$, framed at $p$ by the flags $\ell_+$ and $\ell_-$, which $\Phi$ identifies. Two pairs of pinnings define the same $\Phi$ exactly when they differ by reciprocal rescalings of~$\Pbb^1$. Thus, passing from pinnings to $\Phi$ corresponds to amalgamation of tori.

Since both endpoints of $J_\pm$ lie over $m_\pm$, the restrictions of $\Phi$ to the initial and terminal points of $J_+$ are two maps $\Phi_0,\Phi_1\colon P_+\to P_-$. Thus, $\Phi$ descends to the circles $c_\pm$ if and only if $\Phi_0=\Phi_1$. In that case the glued local system extends across $p$, and forgetting the flag at $p$ we obtain a local system on~$S$. Moreover, $\Phi_0\Phi_1^{-1}$ represents the monodromy of the glued local system around $p$, so by Remark~\ref{rem:classical-puncture-ideal} the condition $\Phi_0=\Phi_1$ is cut out in the chart of $\tri^p_c$ by the puncture ideal~$I_{\tri^p_c}$.

\subsection{Thawing}

Since the proof of the main result of this section is somewhat technical, let us first outline the strategy. The idea is to pass from $\tri^p_c$ to a $p$-isolating triangulation, where the reduction is explicit at the level of quantum tori. The main difficulty is that this requires a flip at $c$, and it is not clear a priori that classes in $\overline\Lbb_{\tri^c}$ have representatives which remain Laurent under this flip. To get around this, we focus on particular sequences of flips, called \emph{sweeps}, which take $\tri^p_c$ to a $p$-isolating triangulation~$\tri^p$. All denominators introduced by a sweep are units in a suitable completion of~$\Tbb_{\tri^p}$. Working in this completion, we show that a sweep induces an injection of reduced quantum tori.

Next, we fill the puncture, so that the sweep takes a class in $\overline\Lbb_{\tri^c}$ to an element of the quantum torus of a triangulation of~$S$. By injectivity and the results of Section~\ref{sec:closing}, it suffices to prove that this element is universally Laurent. By the invariance of upper bounds, we only need to check that it remains Laurent under the flip at each mutable edge~$a$. Suppose first that the eye is not on~$a$. Then the flip at $a$ lifts to a flip outside the eye, which can be moved past the sweep. That is, sweeping and then flipping $a$ has the same effect as first flipping a certain arc $x\ne c$ of $\tri^p_c$ and then performing another sweep. As $x\ne c$, classes in $\overline\Lbb_{\tri^c}$ are represented by elements which remain Laurent under the flip at $x$, hence our element remains Laurent under the flip at~$a$. This argument does not apply to the edge which carries the eye, which is why we consider two sweeps, one for each side of~$c$. They produce eyes on different edges of the same triangulation of $S$, and we show that both take a class to the same element. Thus, for every edge $a$ we can choose a sweep whose eye is not on~$a$.

\begin{defn}
\label{def:sweep}
Let $\tri^p$ be a $p$-regular triangulation of $S^p$ with a single loop $c$ at $p$, and let $t_1,\ldots,t_k$ be the spokes that we pass as we go counterclockwise around $p$ from one half of $c$ to the other. We call the sequence of flips at $c,t_1,\ldots,t_k$, in this order, a \textit{sweep} of~$\tri^p$.
\end{defn}

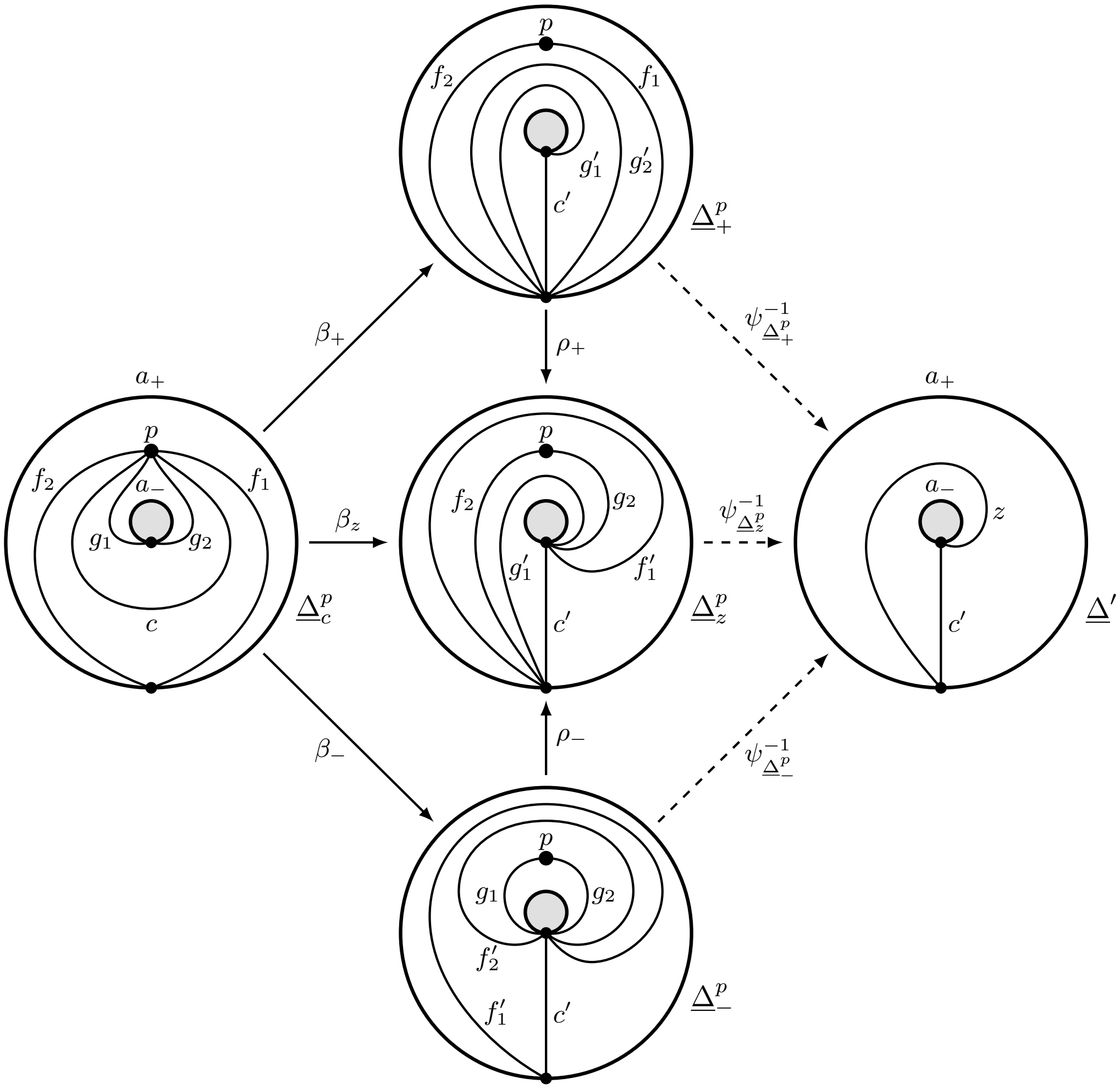
\begin{figure}[h]
    \centering
    \begin{tikzpicture}[x=0.5cm, y=0.5cm, thick]
    \begin{scope}
        \draw[very thick] (0,0) circle (3.5);
        \draw[very thick, fill=black!12] (0,0.5) circle (0.5);
        \draw (0,2.2) .. controls (-1.5,2.2) and (-2.8,1.1) .. (-2.8,-0.3) .. controls (-2.8,-1.8) and (-1.5,-3) .. (0,-3.5);
        \draw (0,2.2) .. controls (1.5,2.2) and (2.8,1.1) .. (2.8,-0.3) .. controls (2.8,-1.8) and (1.5,-3) .. (0,-3.5);
        \draw (0,2.2) .. controls (0.8,1.6) and (1.9,1) .. (1.9,0) .. controls (1.9,-1) and (1,-1.6) .. (0,-1.6) .. controls (-1,-1.6) and (-1.9,-1) .. (-1.9,0) .. controls (-1.9,1) and (-0.8,1.6) .. (0,2.2);
        \draw (0,2.2) .. controls (-0.2,1.6) and (-1,1.1) .. (-1,0.5) .. controls (-1,0) and (-0.4,-0.1) .. (0,0);
        \draw (0,2.2) .. controls (0.2,1.6) and (1,1.1) .. (1,0.5) .. controls (1,0) and (0.4,-0.1) .. (0,0);
        \fill (0,2.2) circle (2.5pt);
        \fill (0,0) circle (2pt);
        \fill (0,-3.5) circle (2pt);
        \node at (0,2.6) {\footnotesize $p$};
        \node at (0,1.3) {\footnotesize $a_-$};
        \node at (-2.6,1.5) {\footnotesize $f_2$};
        \node at (2.6,1.5) {\footnotesize $f_1$};
        \node at (-1.2,0) {\footnotesize $g_1$};
        \node at (1.2,0) {\footnotesize $g_2$};
        \node at (0,-2) {\footnotesize $c$};
        \node at (0,3.9) {\footnotesize $a_+$};
        \node[right] at (3.2,-1.6) {\small $\tri^p_c$};
    \end{scope}
    \begin{scope}[shift={(9.5,9.4)}]
        \draw[very thick] (0,0) circle (3.5);
        \draw[very thick, fill=black!12] (0,0.5) circle (0.5);
        \draw (0,2.6) .. controls (-1.6,2.6) and (-2.8,1.2) .. (-2.8,-0.3) .. controls (-2.8,-1.8) and (-1.5,-3) .. (0,-3.5);
        \draw (0,2.6) .. controls (1.6,2.6) and (2.8,1.2) .. (2.8,-0.3) .. controls (2.8,-1.8) and (1.5,-3) .. (0,-3.5);
        \draw (0,-3.5) .. controls (-0.9,-2.6) and (-1.8,-1.2) .. (-1.8,0) .. controls (-1.8,1.1) and (-1.1,2.1) .. (0,2.1) .. controls (1.1,2.1) and (1.8,1.1) .. (1.8,0) .. controls (1.8,-1.2) and (0.9,-2.6) .. (0,-3.5);
        \draw (0,0) .. controls (0.4,-0.2) and (0.9,0.1) .. (0.9,0.6) .. controls (0.9,1.1) and (0.5,1.6) .. (0,1.6) .. controls (-0.7,1.6) and (-1.1,0.7) .. (-1.1,-0.1) .. controls (-1.1,-1.1) and (-0.5,-2.4) .. (0,-3.5);
        \draw (0,0) to (0,-3.5);
        \fill (0,2.6) circle (2.5pt);
        \fill (0,0) circle (2pt);
        \fill (0,-3.5) circle (2pt);
        \node at (0,3) {\footnotesize $p$};
        \node at (-2.5,1.8) {\footnotesize $f_2$};
        \node at (2.5,1.8) {\footnotesize $f_1$};
        \node at (1.1,-0.3) {\footnotesize $g_1'$};
        \node at (2.3,-0.2) {\footnotesize $g_2'$};
        \node at (0.4,-1.2) {\footnotesize $c'$};
        \node[right] at (3.2,-1.6) {\small $\tri^p_+$};
    \end{scope}
    \begin{scope}[shift={(9.5,-9.4)}]
        \draw[very thick] (0,0) circle (3.5);
        \draw[very thick, fill=black!12] (0,0.5) circle (0.5);
        \draw (0,1.8) .. controls (-0.6,1.8) and (-1,1.4) .. (-1,0.9) .. controls (-1,0.3) and (-0.5,-0.1) .. (0,0);
        \draw (0,1.8) .. controls (0.6,1.8) and (1,1.4) .. (1,0.9) .. controls (1,0.3) and (0.5,-0.1) .. (0,0);
        \draw (0,0) .. controls (-0.8,-0.7) and (-2.1,0) .. (-2.1,1) .. controls (-2.1,2) and (-1.2,2.7) .. (0,2.7) .. controls (1.2,2.7) and (2.1,2) .. (2.1,1) .. controls (2.1,0) and (0.8,-0.7) .. (0,0);
        \draw (0,0) .. controls (0.2,-0.3) and (0.6,-0.7) .. (1.1,-0.7) .. controls (1.8,-0.7) and (2.8,0) .. (2.8,1) .. controls (2.8,2.2) and (1.4,3.1) .. (0,3.1) .. controls (-1.6,3.1) and (-2.8,1.9) .. (-2.8,0.4) .. controls (-2.8,-1.3) and (-1.3,-2.8) .. (0,-3.5);
        \draw (0,0) to (0,-3.5);
        \fill (0,1.8) circle (2.5pt);
        \fill (0,0) circle (2pt);
        \fill (0,-3.5) circle (2pt);
        \node at (0,2.2) {\footnotesize $p$};
        \node at (-1.4,0.9) {\footnotesize $g_1$};
        \node at (1.4,0.9) {\footnotesize $g_2$};
        \node at (-1.4,-0.6) {\footnotesize $f_2'$};
        \node at (-1.2,-1.9) {\footnotesize $f_1'$};
        \node at (0.4,-1.9) {\footnotesize $c'$};
        \node[right] at (3.2,-1.6) {\small $\tri^p_-$};
    \end{scope}
    \begin{scope}[shift={(9.5,0)}]
        \draw[very thick] (0,0) circle (3.5);
        \draw[very thick, fill=black!12] (0,0.5) circle (0.5);
        \draw (0,2.2) .. controls (-1,2.2) and (-1.7,1.2) .. (-1.7,0) .. controls (-1.7,-1.3) and (-0.8,-2.5) .. (0,-3.5);
        \draw (0,2.2) .. controls (0.9,2.2) and (1.5,1.7) .. (1.5,0.9) .. controls (1.5,0.2) and (0.7,-0.5) .. (0,0);
        \draw (0,0) .. controls (0.2,-0.3) and (0.6,-0.7) .. (1.1,-0.7) .. controls (1.8,-0.7) and (2.8,0) .. (2.8,1) .. controls (2.8,2.2) and (1.4,3.1) .. (0,3.1) .. controls (-1.6,3.1) and (-2.8,1.9) .. (-2.8,0.4) .. controls (-2.8,-1.3) and (-1.3,-2.8) .. (0,-3.5);
        \draw (0,0) .. controls (0.4,-0.2) and (0.9,0.1) .. (0.9,0.6) .. controls (0.9,1.1) and (0.5,1.6) .. (0,1.6) .. controls (-0.7,1.6) and (-1.1,0.7) .. (-1.1,-0.1) .. controls (-1.1,-1.1) and (-0.5,-2.4) .. (0,-3.5);
        \draw (0,0) to (0,-3.5);
        \fill (0,2.2) circle (2.5pt);
        \fill (0,0) circle (2pt);
        \fill (0,-3.5) circle (2pt);
        \node at (0,2.6) {\footnotesize $p$};
        \node at (-2,1) {\footnotesize $f_2$};
        \node at (1.9,1) {\footnotesize $g_2$};
        \node at (2.4,-0.6) {\footnotesize $f_1'$};
        \node at (-0.6,-0.6) {\footnotesize $g_1'$};
        \node at (0.4,-1.9) {\footnotesize $c'$};
        \node[right] at (3.2,-1.6) {\small $\tri^p_z$};
    \end{scope}
    \begin{scope}[shift={(19,0)}]
        \draw[very thick] (0,0) circle (3.5);
        \draw[very thick, fill=black!12] (0,0.5) circle (0.5);
        \draw (0,0) to (0,-3.5);
        \draw (0,0) .. controls (0.5,-0.3) and (1.1,0.1) .. (1.1,0.8) .. controls (1.1,1.5) and (0.6,1.9) .. (0,1.9) .. controls (-0.9,1.9) and (-1.8,1) .. (-1.8,-0.1) .. controls (-1.8,-1.3) and (-0.8,-2.6) .. (0,-3.5);
        \fill (0,0) circle (2pt);
        \fill (0,-3.5) circle (2pt);
        \node at (0,1.3) {\footnotesize $a_-$};
        \node at (1.4,0.7) {\footnotesize $z$};
        \node at (0.4,-1.9) {\footnotesize $c'$};
        \node at (0,3.9) {\footnotesize $a_+$};
        \node[right] at (3.2,-1.6) {\small $\tri'$};
    \end{scope}
    \begin{scope}[shorten <=1.9cm, shorten >=1.9cm, inner sep=0pt]
        \draw[->] (0,0) -- node[above left] {\footnotesize $\beta_+$} (9.5,9.4);
        \draw[->] (0,0) -- node[above=3pt] {\footnotesize $\beta_z$} (9.5,0);
        \draw[->] (0,0) -- node[below left] {\footnotesize $\beta_-$} (9.5,-9.4);
        \draw[->] (9.5,9.4) -- node[right=3pt] {\footnotesize $\rho_+$} (9.5,0);
        \draw[->] (9.5,-9.4) -- node[right=3pt] {\footnotesize $\rho_-$} (9.5,0);
        \draw[->, dashed] (9.5,9.4) -- node[above right] {\footnotesize $\psi^{-1}_{\tri^p_+}$} (19,0);
        \draw[->, dashed] (9.5,0) -- node[above=3pt] {\footnotesize $\psi^{-1}_{\tri^p_z}$} (19,0);
        \draw[->, dashed] (9.5,-9.4) -- node[below right] {\footnotesize $\psi^{-1}_{\tri^p_-}$} (19,0);
    \end{scope}
    \end{tikzpicture}
    \caption{The sweeps $\beta_\pm$ and the eye-rolls~$\rho_\pm$.}
    \label{fig:sweep}
\end{figure}

\begin{example}
\label{ex:sweeps}
The spokes of $\tri^p_c$ at $p$ are halves of $c,g_1,g_2,c,f_1,f_2$ in the counterclockwise order, see Figure~\ref{fig:cyl}. Hence, we have two sweeps, $\beta_+$ at $c,g_1,g_2$ and $\beta_-$ at $c,f_1,f_2$, resulting in $p$-isolating triangulations~$\tri^p_\pm$. We also consider the sequence $\beta_z$ of flips at $c,f_1,g_1$, where the last two commute. It results in a $p$-isolating triangulation $\tri^p_z$, which is related to $\tri^p_\pm$ by eye-rolls~$\rho_\pm$. All three triangulations are shown in Figure~\ref{fig:sweep}. They are subordinate to the same regular triangulation $\tri'$ of $S$, with eyes on $a_+$, $a_-$, and $z$, as the subscripts indicate. Note that $\tri'$ is the flip of $\tri$ at the arc glued from $f_1$ and~$g_1$.
\end{example}

For the remainder of the text we label the edges of a $p$-eye as in Figure~\ref{fig:eye-square}. If the triangulation is the result of a sweep at $c,t_1,\ldots,t_k$, we choose the labels so that the spokes at $p$ before the sweep are $c,t_1,\ldots,t_k,c,e_4,e_2$ in the counterclockwise order. Thus, $e_4=f_1$ and $e_2=f_2$ in $\tri^p_+$, while $e_4=g_1$ and $e_2=g_2$ in~$\tri^p_-$.

\begin{lemma}
\label{lem:sweep-shape}
Let $\beta$ be a sweep from $\tri^p_1$ to $\tri^p_2$, with flips at $c,t_1,\ldots,t_k$. Suppose that $\tri^p_1$ has only two other spokes $s_1,s_2$ at $p$, so that its spokes at $p$ are $c,t_1,\ldots,t_k,c,s_1,s_2$ in the counterclockwise order.
\begin{enumerate}
\item Every triangulation along $\beta$ is $p$-regular, and $\tri^p_2$ is $p$-isolating, with $s_1$ and $s_2$ being the inner edges of its $p$-eye.
\item With the lattices along $\beta$ identified with $\La_{\tri^p_1}$ by the maps $\sigma_a$ from~\eqref{eq:flip-morphism}, we have
$$
\beta=\mu^q_{b_k}\cdots\mu^q_{b_0}
$$
with $b_j=c+t_1+\cdots+t_j$. As elements of $\La_{\tri^p_1}$, the inner edges of the $p$-eye of $\tri^p_2$ are $e_2=s_2$ and $e_4=s_1+c+b_k$. Moreover, $(b_j,e_2)=1$ for all~$j$.
\end{enumerate}
\end{lemma}

\begin{proof}
Recall that $\tri^p_1$ is $p$-regular and $c$ is its only loop at~$p$. Then $k\ge2$, since for $k=1$ the triangle $(c,t_1,t_1)$ would be self-folded with a folded arc incident to~$p$. So the triangles $(c,t_1,t_k)$ and $(c,s_1,s_2)$ containing $c$ are not self-folded, and the flip at $c$ joins the far ends of $t_1$ and~$s_2$. Inductively, before the flip at $t_j$ the spokes at $p$ are $t_j,\ldots,t_k,s_1,s_2$, none of them a loop, and this flip replaces $t_j$ by an arc joining the far ends of its neighbors. Since a folded arc incident to $p$ either lies inside a loop at $p$ or is the only spoke at $p$, every triangulation along $\beta$ is $p$-regular. Finally, $\tri^p_2$ has only the spokes $s_1$ and $s_2$, so it is $p$-isolating, and these are the inner edges of its $p$-eye.

By Example~\ref{ex:noloop}, if $p$ has no loops and at least three spokes, then $(u,v)=1$ when the spoke $v$ follows the spoke $u$ clockwise, and $(u,v)=0$ when $u$ and $v$ are not neighbors. The triangles containing $c$ show that this also holds for $c$ in~$\tri^p_1$. So the mutation at $b_0=c$ adds $c$ only to the vectors of $t_1$ and $s_1$, and inductively the flip at $t_j$ is the mutation at $b_j$, which, among the spokes at $p$, adds $b_j$ only to the vector of the next one counterclockwise. Thus the vector of $s_2$ never changes, and that of $s_1$ becomes $s_1+c+b_k$ at the last flip, so $e_2=s_2$ and $e_4=s_1+c+b_k$. Finally, $(b_j,s_2)=(c,s_2)=1$, since no $t_i$ shares a triangle with $s_2$ in~$\tri^p_1$.
\end{proof}

The critical feature of a sweep is that every denominator it introduces is a unit of the completion~$\widehat{\Tbb}_{\tri^p_2;e_4}$. Indeed, in the notation of Lemma~\ref{lem:sweep-shape} we have $(b_j,e_4)=-(b_j,e_2)=-1$, so each $Y_{-b_j}$ has $e_4$-degree~$1$. By Lemma~\ref{lem:rational}, each $\mu^q_{b_j}$, and hence $\beta$, extends to an automorphism of $\mathcal{K}_{\tri^p_2;e_4}$ which restricts to an automorphism of $\widehat{\Tbb}_{\tri^p_2;e_4}$, and we denote these extensions by the same symbols. This allows us to carry the puncture ideal along the whole sweep in one go.

\begin{lemma}
\label{lem:sweep-ideal}
In the notation of Lemma~\ref{lem:sweep-shape}, let $\widehat{\Tbb}=\widehat{\Tbb}_{\tri^p_2;e_4}$ and $\widehat I=\widehat I_{\tri^p_2;e_4}$. Then
$$
\widehat{\Tbb}\,\beta(I_{\tri^p_1}) = \widehat{I}, \qquad \beta^{-1}(\widehat{I}) \cap \Tbb_{\tri^p_1} = I_{\tri^p_1}.
$$
\end{lemma}

\begin{proof}
By Lemma~\ref{lem:sweep-shape}, every triangulation along $\beta$ is $p$-regular. We identify the lattices along $\beta$ as in that lemma, so that all quantum tori along $\beta$ coincide, and denote them by~$\Tbb$. Let $\mu^q_b$ with $b=b_j$ be one of the mutations in $\beta$, given by the flip of a triangulation $\tri^p$ at an arc $a$ with flip~$a'$. The vectors of $a$ and $a'$ are $\pm b$, so the elements of the Ore sets $O_a$ and $O_{a'}$ are units of~$\widehat\Tbb$. Hence $\widehat\Tbb\,\mu^q_b(I_{\tri^p})=\widehat\Tbb I_{F_a(\tri^p)}$ by Lemma~\ref{lem:transport}, and the first equality follows by applying this to all the mutations in $\beta$ in turn.

Since $\beta$ is an automorphism of $\widehat\Tbb$, the second equality now reads $\widehat\Tbb I_{\tri^p_1}\cap\Tbb=I_{\tri^p_1}$. We prove that $\widehat\Tbb I_{\tri^p}\cap\Tbb=I_{\tri^p}$ for every triangulation $\tri^p$ along $\beta$, by induction on the number of flips needed to reach~$\tri^p_2$. The base case $\tri^p=\tri^p_2$ is Lemma~\ref{lem:eyesat}. With $\mu^q_b$ as above, assume the claim for $F_a(\tri^p)$, let $A\in\widehat\Tbb I_{\tri^p}\cap\Tbb$, and choose $u\in O_{a'}$ with $u\mu^q_b(A)\in\Tbb$. By the induction hypothesis, $u\mu^q_b(A)\in\widehat\Tbb I_{F_a(\tri^p)}\cap\Tbb=I_{F_a(\tri^p)}$, and therefore $\mu^q_b(A)\in I_{F_a(\tri^p),a'}$. Lemma~\ref{lem:transport} now gives $A\in I_{\tri^p,a}$. Hence $A\in I_{\tri^p,a}\cap\Tbb=I_{\tri^p}$ by Lemma~\ref{lem:saturation}.
\end{proof}

\begin{lemma}
\label{lem:polefree}
Consider an inner edge $e$ of the $p$-eye of a $p$-isolating triangulation~$\tri^p$. Let $y\in\widehat{\Tbb}_{\tri^p;e}$ normalize $\widehat I_{\tri^p;e}$, and $y_0$ be the degree $0$ component of~$y$. Then $y_0\in C_{\tri^p}$ and
$$
y \in y_0 + \widehat I_{\tri^p;e}.
$$
\end{lemma}

\begin{proof}
Throughout the proof we drop the subscripts of $\widehat I$, $I$, and~$C$. Set $H=1+qY_e$, and write $y=\sum_ny_n$ with $y_n\in\Tbb_n$. Since $H\in\widehat I$ and $y$ normalizes $\widehat I$, we have $Hy\in\widehat I$. As $I$ is generated by elements of degree $0$, the degree $n$ component $Hy_n$ of $Hy$ lies in $I$ for all~$n$. Therefore,
$$
(1-q^{2n})y_n=Hy_n-q^{2n}y_nH\in I,
$$
so $y_n\in I$ for all $n\ne0$ by the proof of Lemma~\ref{lem:eye-normalizer}. Thus, $y-y_0\in\widehat I$. Finally, $y_0\in\Tbb_0=C$, since $Y_{e_2+e_4}$ is central.
\end{proof}

We can now show that a sweep induces an injection of reduced quantum tori. In the notation of Lemma~\ref{lem:sweep-ideal}, let $A\in N_{\tri^p_1}$. Then $\widehat I\beta(A)=\widehat\Tbb\beta(I_{\tri^p_1}A)\subseteq\widehat I$, so $\beta(A)$ normalizes~$\widehat I$. By Lemma~\ref{lem:polefree}, its degree $0$ component $\beta(A)_0$ satisfies
\begin{equation}
\label{eq:beta-zero}
\beta(A)\in\beta(A)_0+\widehat I_{\tri^p_2;e_4}.
\end{equation}
We now consider the map
$$
\widetilde{\beta}\colon\overline\Tbb_{\tri^p_1}\to\overline\Tbb_{\tri^p_2}, \qquad A + I_{\tri^p_1}\mapsto \beta(A)_0 + I_{\tri^p_2}.
$$

\begin{lemma}
\label{lem:sweep}
The map $\widetilde\beta$ is a well-defined injective ring homomorphism, which restricts to an isomorphism $\overline\Lbb_{\tri^p_1}\simeq\overline\Lbb_{\tri^p_2}$.
\end{lemma}

\begin{proof}
Let $N(\widehat I)$ be the normalizer of $\widehat I$ in~$\widehat\Tbb$. Since $\widehat I\cap\Tbb_{\tri^p_2}=I_{\tri^p_2}$ by Lemma~\ref{lem:eyesat}, Lemma~\ref{lem:polefree} implies that the inclusion $\Tbb_{\tri^p_2}\subset\widehat\Tbb$ induces a ring isomorphism
$$
\overline\Tbb_{\tri^p_2}\simeq N(\widehat I)/\widehat I
$$
with the inverse $y+\widehat I\mapsto y_0+I_{\tri^p_2}$. By Lemma~\ref{lem:sweep-ideal}, $\beta$ induces an injective ring homomorphism $\overline\Tbb_{\tri^p_1}\to N(\widehat I)/\widehat I$. Composing it with the inverse above, we obtain~$\widetilde\beta$. Finally, if $A\in\Lbb_{\tri^p_1}\cap N_{\tri^p_1}$, then $\beta(A)\in\Lbb_{\tri^p_2}$, so $\beta(A)-\beta(A)_0\in\widehat I\cap\Tbb_{\tri^p_2}=I_{\tri^p_2}$ by~\eqref{eq:beta-zero}. Therefore, $\widetilde\beta$ maps $A+I_{\tri^p_1}$ to $\beta(A)+I_{\tri^p_2}$, which defines an isomorphism $\overline\Lbb_{\tri^p_1}\simeq\overline\Lbb_{\tri^p_2}$ by Theorem~\ref{thm:intertwine}.
\end{proof}

Next, we fill the puncture. Composing the two sweeps with the inverses of the filling isomorphisms, we obtain a pair of injective homomorphisms
$$
\eta_\pm=\psi_{\tri^p_\pm}^{-1}\circ\widetilde\beta_\pm\colon\overline\Tbb_{\tri^p_c}\hookrightarrow\Tbb_{\tri'}.
$$
For $A\in N_{\tri^p_c}$, we write $\eta_\pm(A)$ for the image of the class $A+I_{\tri^p_c}$. Our next goal is to show that these two homomorphisms coincide. For that, we use that $\tri^p_+$ and $\tri^p_-$ are related by eye-rolls.

\begin{lemma}
\label{lem:compare}
We have $\eta_+=\eta_-$.
\end{lemma}
\begin{proof}
The triangulation $\tri^p_z$ is related to $\tri^p_\pm$ via the eye-rolls $\rho_\pm$, see Figure~\ref{fig:sweep}. Thus, $\beta_z=\mu^q_{\rho_+}\beta_+=\mu^q_{\rho_-}\beta_-$ by thinness of the Ptolemy groupoid and Theorem~\ref{thm:functor}. By~\eqref{eq:beta-zero} and the definition of $\eta_\pm$, for all $A\in N_{\tri^p_c}$ we have
$$
\beta_\pm(A)\in\psi_{\tri^p_\pm}(\eta_\pm(A))+\widehat I_{\tri^p_\pm;e_4},
$$
where $e_4=f_1$ in $\tri^p_+$ and $e_4=g_1$ in~$\tri^p_-$. The eye-roll $\rho_\pm$ replaces the inner edge $e_4$ by $e_\pm$, where $e_+=g_2$ and $e_-=f_2$. Therefore, Lemma~\ref{lem:sweeproll} gives
$$
\beta_z(A)\in\psi_{\tri^p_z}(\eta_\pm(A))+\widehat I_{\tri^p_z;e_\pm},
$$
where $\beta_z(A)\in\Frac(\Tbb_{\tri^p_z})$ is viewed as an element of~$\mathcal{K}_{\tri^p_z;e_\pm}$.

The two inclusions hold in different completions, so we first clear the denominators of~$\beta_z(A)$. Assume that there exists $P\in\Tbb_{\tri^p_z}$ such that $P\beta_z(A)\in\Tbb_{\tri^p_z}$ and $P$ is a unit of~$\widehat\Tbb_{\tri^p_z;e_+}$. Let $D_\pm\in N_{\tri^p_z}$ represent the classes $\psi_{\tri^p_z}(\eta_\pm(A))$. Then
$$
P\beta_z(A)-PD_\pm\in\widehat I_{\tri^p_z;e_\pm}.
$$
Both differences lie in $\Tbb_{\tri^p_z}$, and hence in $I_{\tri^p_z}$ by Lemma~\ref{lem:eyesat}. Therefore, $P(D_+-D_-)\in I_{\tri^p_z}$. Since $P$ is a unit of $\widehat\Tbb_{\tri^p_z;e_+}$, the difference $D_+-D_-$ lies in $\widehat I_{\tri^p_z;e_+}$, and hence in $I_{\tri^p_z}$ by the same lemma. This means that $\eta_+(A)=\eta_-(A)$.

It remains to construct such~$P$. Choose $u$ in the Ore set $O_c$ such that $\mu^q_c(uA)=u\mu^q_c(A)$ is a Laurent polynomial. The other two flips of $\beta_z$, at $f_1$ and $g_1$, create denominators which are products of binomials $1+q^mY_{f_1'}$ and $1+q^mY_{g_1'}$. Hence there is a product $u'$ of such binomials for which both $P=u'\beta_z(u)$ and $P\beta_z(A)=u'\beta_z(uA)$ lie in~$\Tbb_{\tri^p_z}$. Here $u'$ is a unit of $\widehat\Tbb_{\tri^p_z;e_+}$, because $Y_{f_1'}$ and $Y_{g_1'}$ have $e_+$-degree~$\pm1$. The element $\beta_z(u)$ is a unit as well, since it is the image of the unit $u$ of $\widehat\Tbb_{\tri^p_+;f_1}$ under the automorphism $\beta_+$ followed by the isomorphism $\mu^q_{\rho_+}$ of Lemma~\ref{lem:sweeproll}. This completes the proof.
\end{proof}

\begin{figure}[ht]
    \centering
    \begin{tikzpicture}[x=0.5cm, y=0.5cm, thick]
    \begin{scope}
        \draw[very thick] (0,0) circle (3.5);
        \draw[very thick, fill=black!12] (0,0.5) circle (0.5);
        \draw (0,2.2) .. controls (-1.5,2.2) and (-2.8,1.1) .. (-2.8,-0.3) .. controls (-2.8,-1.8) and (-1.5,-3) .. (0,-3.5);
        \draw (0,2.2) .. controls (1.5,2.2) and (2.8,1.1) .. (2.8,-0.3) .. controls (2.8,-1.8) and (1.5,-3) .. (0,-3.5);
        \draw (0,2.2) .. controls (0.8,1.6) and (1.9,1) .. (1.9,0) .. controls (1.9,-1) and (1,-1.6) .. (0,-1.6) .. controls (-1,-1.6) and (-1.9,-1) .. (-1.9,0) .. controls (-1.9,1) and (-0.8,1.6) .. (0,2.2);
        \draw (0,2.2) .. controls (-0.2,1.6) and (-1,1.1) .. (-1,0.5) .. controls (-1,0) and (-0.4,-0.1) .. (0,0);
        \draw (0,2.2) .. controls (0.2,1.6) and (1,1.1) .. (1,0.5) .. controls (1,0) and (0.4,-0.1) .. (0,0);
        \fill (0,2.2) circle (2.5pt);
        \fill (0,0) circle (2pt);
        \fill (0,-3.5) circle (2pt);
        \node at (0,2.6) {\footnotesize $p$};
        \node at (0,1.3) {\footnotesize $a_-$};
        \node at (-2.6,1.5) {\footnotesize $f_2$};
        \node at (2.6,1.5) {\footnotesize $f_1$};
        \node at (-1.2,0) {\footnotesize $g_1$};
        \node at (1.2,0) {\footnotesize $g_2$};
        \node at (0,-2) {\footnotesize $c$};
        \node at (0,3.9) {\footnotesize $a_+$};
        \node[right] at (3.2,-1.6) {\small $\tri^p_c$};
    \end{scope}
    \begin{scope}[shift={(10.5,0)}]
        \draw[very thick] (0,0) circle (3.5);
        \draw[very thick, fill=black!12] (0,0.5) circle (0.5);
        \draw (0,2.2) .. controls (-1.5,2.4) and (-2.6,1.4) .. (-2.6,0) .. controls (-2.6,-1.7) and (-1.4,-2.9) .. (0,-3.5);
        \draw (0,2.2) .. controls (-1.2,2.1) and (-2.1,1.2) .. (-2.1,0) .. controls (-2.1,-1.3) and (-1.2,-2.1) .. (0,-2.1) .. controls (1.5,-2.1) and (2.8,-1) .. (2.8,0.5) .. controls (2.8,2) and (1.6,3.1) .. (0,3.1) .. controls (-1.8,3.1) and (-3.1,1.8) .. (-3.1,0.1) .. controls (-3.1,-1.7) and (-1.6,-3) .. (0,-3.5);
        \draw (0,2.2) .. controls (0.7,1.6) and (1.6,1) .. (1.6,0) .. controls (1.6,-0.9) and (0.9,-1.4) .. (0,-1.4) .. controls (-0.9,-1.4) and (-1.6,-0.9) .. (-1.6,0) .. controls (-1.6,1) and (-0.7,1.6) .. (0,2.2);
        \draw (0,2.2) .. controls (-0.2,1.6) and (-1,1.1) .. (-1,0.5) .. controls (-1,0) and (-0.4,-0.1) .. (0,0);
        \draw (0,2.2) .. controls (0.2,1.6) and (1,1.1) .. (1,0.5) .. controls (1,0) and (0.4,-0.1) .. (0,0);
        \fill (0,2.2) circle (2.5pt);
        \fill (0,0) circle (2pt);
        \fill (0,-3.5) circle (2pt);
        \node at (0,2.6) {\footnotesize $p$};
        \node at (-0.5,-2.7) {\footnotesize $f_2$};
        \node at (2.4,0.7) {\footnotesize $f_1'$};
        \node at (0,-1) {\footnotesize $c$};
        \node[right] at (3.2,-1.6) {\small $F_{f_1}(\tri^p_c)$};
    \end{scope}
    \begin{scope}[shift={(0,-10)}]
        \draw[very thick] (0,0) circle (3.5);
        \draw[very thick, fill=black!12] (0,0.5) circle (0.5);
        \draw (0,0) to (0,-3.5);
        \draw (0,0) .. controls (0.5,-0.3) and (1.1,0.1) .. (1.1,0.8) .. controls (1.1,1.5) and (0.6,1.9) .. (0,1.9) .. controls (-0.9,1.9) and (-1.8,1) .. (-1.8,-0.1) .. controls (-1.8,-1.3) and (-0.8,-2.6) .. (0,-3.5);
        \fill (0,0) circle (2pt);
        \fill (0,-3.5) circle (2pt);
        \node at (0,1.3) {\footnotesize $a_-$};
        \node at (1.4,0.7) {\footnotesize $z$};
        \node at (0.4,-1.9) {\footnotesize $c'$};
        \node[right] at (3.2,-1.6) {\small $\tri'$};
    \end{scope}
    \begin{scope}[shift={(10.5,-10)}]
        \draw[very thick] (0,0) circle (3.5);
        \draw[very thick, fill=black!12] (0,0.5) circle (0.5);
        \draw (0,0) .. controls (0.6,-0.4) and (1.6,0) .. (1.6,0.9) .. controls (1.6,1.7) and (0.9,2.2) .. (0,2.2) .. controls (-1.2,2.2) and (-1.9,1.2) .. (-1.9,0) .. controls (-1.9,-1.4) and (-0.9,-2.6) .. (0,-3.5);
        \draw (0,0) .. controls (0.4,-0.1) and (0.9,0.1) .. (0.9,0.6) .. controls (0.9,1.1) and (0.5,1.5) .. (0,1.5) .. controls (-0.6,1.5) and (-1.1,1) .. (-1.1,0.2) .. controls (-1.1,-0.7) and (-0.5,-1.3) .. (0.3,-1.3) .. controls (1.6,-1.3) and (2.6,-0.3) .. (2.6,0.9) .. controls (2.6,2.1) and (1.5,2.9) .. (0,2.9) .. controls (-1.6,2.9) and (-2.8,1.8) .. (-2.8,0.2) .. controls (-2.8,-1.5) and (-1.5,-2.8) .. (0,-3.5);
        \fill (0,0) circle (2pt);
        \fill (0,-3.5) circle (2pt);
        \node at (1.9,0.8) {\footnotesize $z$};
        \node at (2.1,-1) {\footnotesize $c''$};
        \node[right] at (3.2,-1.6) {\small $F_{c'}(\tri')$};
    \end{scope}
    \begin{scope}[shorten <=1.9cm, shorten >=1.9cm, inner sep=0pt]
        \draw[->] (0,0) -- node[above=3pt] {\footnotesize $F_{f_1}$} (10.5,0);
        \draw[->] (0,-10) -- node[above=3pt] {\footnotesize $F_{c'}$} (10.5,-10);
        \draw[->, dashed] (0,0) to (0,-10);
        \draw[->, dashed] (10.5,0) to (10.5,-10);
    \end{scope}
    \end{tikzpicture}
    \caption{The flip of $\tri^p_c$ at $f_1$ descends to the flip of $\tri'$ at~$c'$.}
    \label{fig:twist}
\end{figure}
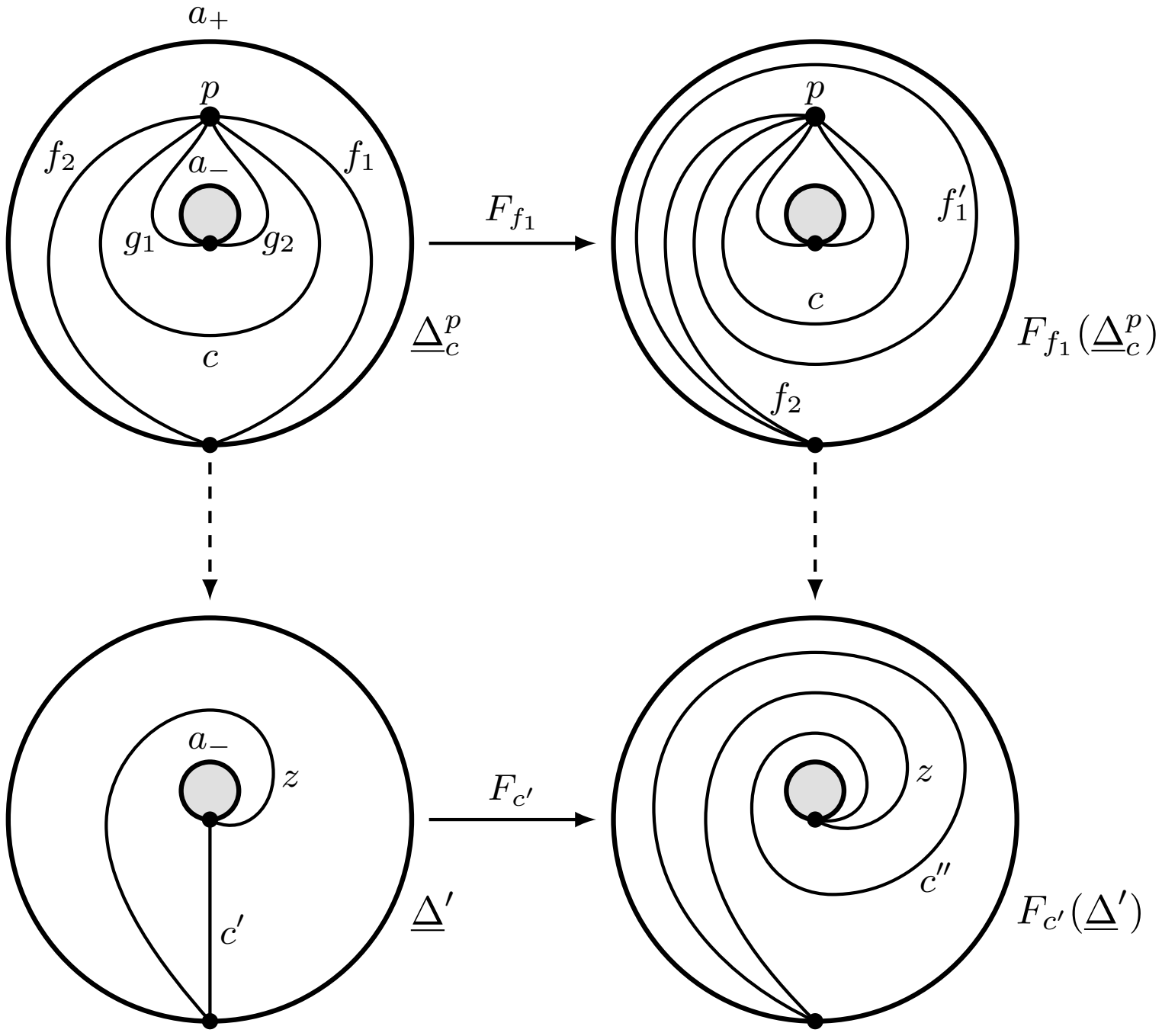

It remains to show that the element $\eta_+(A)=\eta_-(A)$ is universally Laurent for every $A\in\Lbb^c_{\tri^p_c}\cap N_{\tri^p_c}$, which we do by moving the flips of $\tri'$ past one of the two sweeps. Collapsing the $p$-eye of $\tri^p_+$ identifies the arcs outside of it with the arcs of $\tri'$ other than~$a_+$.

\begin{lemma}
\label{lem:exchange}
For every mutable arc $a\ne a_+$ of $\tri'$ there exist an arc $x\ne c$ of $\tri^p_c$ and a sweep $\beta'$ of $F_x(\tri^p_c)$ such that
$$
\fl^q_a\circ\beta_+=\beta'\circ\fl^q_x.
$$
Moreover, $f_1$ and $f_2$ are the only spokes of $F_x(\tri^p_c)$ at $p$ which $\beta'$ does not flip.
\end{lemma}

\begin{proof}
By thinness of the Ptolemy groupoid and Theorem~\ref{thm:functor}, it suffices to find $x$ and $\beta'$ such that $\beta'$ ends at~$F_a(\tri^p_+)$. If $a$ lies outside of the isolating cylinder, the flip at $a$ commutes with those of $\beta_+$, and we take $x=a$ and $\beta'=\beta_+$.

For $a=a_-$, let us take $x=a$. The flip of $\tri^p_c$ at $a_-$ creates a new spoke $h$ between $g_1$ and $g_2$, which is not a loop, since it joins $p$ to a vertex of~$\tri'$. Therefore, $F_x(\tri^p_c)$ is $p$-regular with a single loop $c$ at $p$, and we let $\beta'$ be its sweep at $c,g_1,h,g_2$. To see that it ends at $F_a(\tri^p_+)$, we move the flip at $a_-$ past those of~$\beta_+$. It commutes with the flips at $g_2$ and $c$, while the pentagon relation replaces the flips at $g_1,a_-$ by those at $a_-,g_1,h$.

Finally, let $a$ be $c'$ or $z$, and let $\tau$ be the Dehn twist of the cylinder bounded by $a_-$ and $c$ that takes $g_1$ to~$g_2$. It also takes $c'$ to $z$, so we have $F_{g_1}(\tri^p_c)=\tau(\tri^p_c)$ and $F_{c'}(\tri^p_+)=\tau(\tri^p_+)$. Hence, if $a=c'$, we take $x=g_1$ and $\beta'=\tau(\beta_+)$. Similarly, if $a=z$, we take $x=g_2$ and $\beta'=\tau^{-1}(\beta_+)$. For the sweep $\beta_-$ and $a=c'$, the same argument gives $x=f_1$, see Figure~\ref{fig:twist}.
\end{proof}

By symmetry, the lemma also holds for $\beta_-$ and $a\ne a_-$, with $f_1,f_2$ replaced by $g_1,g_2$. We can now state and prove the main technical result of this section.

\begin{theorem}
\label{thm:thaw}
The inclusion~\eqref{eq:red-in-phi} is an isomorphism, that is, $\overline\Lbb_{\tri^p_c}=\overline\Lbb_{\tri^c}$.
\end{theorem}

\begin{proof}
By Lemma~\ref{lem:compare}, we may write $\eta=\eta_+=\eta_-$. By Lemma~\ref{lem:sweep} and Theorem~\ref{thm:equi}, the homomorphism $\eta$ restricts to an isomorphism $\overline\Lbb_{\tri^p_c}\simeq\Lbb_{\tri'}$. Since $\eta$ is injective, it suffices to show that it maps $\overline\Lbb_{\tri^c}$ to $\Lbb_{\tri'}$, that is, $\eta(A)\in\Lbb_{\tri'}$ for every $A\in\Lbb^c_{\tri^p_c}\cap N_{\tri^p_c}$.

By the invariance of upper bounds, we need to show that $\fl^q_a(\eta(A))\in\Tbb_{F_a(\tri')}$ for every mutable arc $a$ of~$\tri'$. We prove this for $a\ne a_+$ using $\eta=\eta_+$. The proof for $a=a_+$ is the same, with $\eta=\eta_-$ instead. Let $\tri^p=\tri^p_+$, $\beta=\beta_+$, and let $x$ and $\beta'$ be as in Lemma~\ref{lem:exchange}. As $x\ne c$, the element $A'=\fl^q_x(A)$ lies in $\Tbb_{F_x(\tri^p_c)}$. Hence, $\fl^q_a(\beta(A))=\beta'(A')$ lies in the completion~$\widehat\Tbb_{F_a(\tri^p);e_4}$. By Lemma~\ref{lem:rational}, $\fl^q_a$ preserves the $e_4$-degree, since $a$ pairs trivially with the inner edges $e_2=f_2$ and $e_4=f_1$ of the $p$-eye. Comparing the components of degree $0$, we obtain
$$
\fl^q_a\bigl(\beta(A)_0\bigr)=\beta'(A')_0\in C_{F_a(\tri^p)}.
$$

It remains to pass from $\beta(A)_0$ to~$\eta(A)$. In $\tri'$, the arc $a_+$ belongs to the triangle with sides $a_+,c',z$ and to at most one other triangle, which contains neither $c'$ nor~$z$. Hence $a$ shares at most one triangle with $a_+$, and by Lemma~\ref{lem:outside-flip} we have
\[
\fl^q_a(\eta(A))=\fl^q_a\bigl(\psi_{\tri^p}^{-1}(\beta(A)_0+I_{\tri^p})\bigr)=\psi_{F_a(\tri^p)}^{-1}\bigl(\beta'(A')_0+I_{F_a(\tri^p)}\bigr)\in\Tbb_{F_a(\tri')}. \qedhere
\]
\end{proof}

\begin{cor}
\label{cor:cut-indep}
The algebra $\overline\Lbb_{\tri^c}$ is canonically isomorphic to $\overline\Lbb_{S^p}$, and hence does not depend on~$\tri^c$.
\end{cor}

\subsection{Mapping class equivariance}

Recall from Section~\ref{sec:cut-glue} that gluing along $\phi$ induces a homomorphism $\Gamma_{S^c;c_\pm}\to\Gamma_{S;c}$. It factors through $\Gamma_{S^p;p}$, and thus $\Gamma_{S^c;c_\pm}$ acts on~$\overline\Lbb_{S^p}$. We now show that the gluing isomorphisms respect both this action and the identifications of Corollary~\ref{cor:cut-indep}.

\begin{theorem}
\label{thm:mcg}
Let $S$ be obtained from $S^c$ by gluing the Coxeter boundaries $c_\pm$ along $\phi$, and suppose that the connected component of $S$ containing $c$ has non-empty boundary.
\begin{enumerate}
\item Let $\tri^c_1,\tri^c_2$ be a pair of regular $c_\pm$-isolating triangulations of $S^c$, and let $\tri_i=\Gc_\phi(\tri^c_i)$. Then we have a commutative square of isomorphisms
$$
\begin{tikzcd}
\Lbb_{\tri_1} \arrow[r, "\kappa_{\tri^c_1}"] \arrow[d]
& \overline\Lbb_{\tri^c_1} \arrow[d] \\
\Lbb_{\tri_2}  \arrow[r, "\kappa_{\tri^c_2}"]
& \overline\Lbb_{\tri^c_2}
\end{tikzcd}
$$
where the vertical maps are induced by the corresponding morphisms in $\Pt(S)$ and $\Pt(S^p)$.
\item The action of $\Gamma_{S^c;c_\pm}$ on $\overline\Lbb_{S^p}$ factors through $\Gamma_{S^c;\phi}\simeq\Gamma_{S;c}$, and the isomorphism $\psi_p\colon\Lbb_S\simeq\overline\Lbb_{S^p}$ induced by the maps~$\kappa_{\tri^c}$ is $\Gamma_{S;c}$-equivariant.
\end{enumerate}
\end{theorem}

\begin{proof}
Once we identify $\Lbb_{\tri_i}$ with $\Lbb_S$ and $\overline\Lbb_{\tri^c_i}$ with $\overline\Lbb_{S^p}$, the vertical maps become identities, and by~\eqref{eq:gluing-iso} both horizontal maps become~$\psi_p$. This proves the first claim. The second one follows from Theorem~\ref{thm:fill}, since the composition of $\Gamma_{S^c;c_\pm}\to\Gamma_{S^p;p}$ with $\pi_p$ is the quotient map onto $\Gamma_{S^c;\phi}\simeq\Gamma_{S;c}$.
\end{proof}
\bibliographystyle{alpha}

\end{document}